\documentclass[preprint,10pt,sort&compress]{elsarticle}
\usepackage{booktabs}
\usepackage{multirow}
\usepackage{amsmath}
\usepackage{tikz} 
\usetikzlibrary{calc}
\usepackage{mathrsfs} 
\usepackage{amssymb}
\usepackage{geometry}
\usepackage{longtable}
\usepackage{epstopdf}
\usepackage{color}
\usepackage{caption}
\usepackage[T1]{fontenc}
\usepackage{lmodern}
\usepackage{amsthm}
\usepackage[hidelinks]{hyperref}
\usepackage{graphicx}
\usepackage{subcaption} 
\usepackage{float}
\usepackage{diagbox}
\usepackage[section]{placeins}
\usepackage{bm}
\usepackage{blindtext}
\usepackage{overpic}
\numberwithin{equation}{section}
\journal{IMA Journal of Numerical Analysis}
\newtheorem{lemma}{Lemma}
\newtheorem{corollary}{Corollary}
\newtheorem{theorem}{Theorem}
\newtheorem{remark}{Remark}

\usepackage{centernot}
\usepackage{microtype}
\usepackage{mathtools}

\renewcommand{\div}{\operatorname{div}}
\newcommand{\IkK}{\widetilde{I}_k^K}

\newcommand{\Ikh}{\widetilde{I}_k^h}

\date{}

\newcommand{\IkF}{\widetilde I_k^F}
\begin{document}

\begin{frontmatter}
\title{An interpolation-based virtual element method for the steady incompressible Navier--Stokes equations}

\author[addr1]{Wenhao Zhu}
\ead{zhuwenhao@gs.zzu.edu.cn}
\author[addr1]{Jikun Zhao\corref{cor1}}
\ead{jkzhao@zzu.edu.cn}
\author[addr2]{Bei Zhang}
\ead{beizhang@haut.edu.cn}

\cortext[cor1]{Corresponding author.}

\address[addr1]{School of Mathematics and Statistics, Zhengzhou University, Zhengzhou 450001, PR China}
\address[addr2]{School of Mathematics and Statistics, Henan University of Technology, Zhengzhou 450001, PR China}

\begin{abstract}
We develop a conforming stabilization-free virtual element method for the steady incompressible Navier--Stokes equations on polygonal and polyhedral meshes. 
For $k\geq2$, the local velocity space requires no enhancement in two dimensions and only partial face enhancement in three dimensions.
From the degrees of freedom of this space, we construct a continuous piecewise polynomial interpolant using a simplicial subdivision of each element together with the standard $H^1$-projection and a modified polynomial projection.
The modified projection uses only the $H^1$-projection and the available moments through degree $k-2$, so no further enhancement is needed.
The interpolant preserves polynomials of degree at most $k$ and is uniformly equivalent to the virtual element function in the $L^2$-norm and the $H^1$-seminorm. 
We evaluate the viscous and skew-symmetric convective forms on the velocity interpolant, while the incompressibility constraint ensures that the virtual velocity is exactly divergence-free.
Under a small-data condition and for sufficiently regular exact solutions, we obtain error estimates of order $k$ for the velocity in the $H^1$-seminorm and the pressure in the $L^2$-norm.
Numerical comparisons with the standard conforming virtual element method indicate that the proposed method generally requires less assembly time, yields smaller velocity and pressure errors on the most anisotropic mesh, and shows more robust Picard convergence in the low-viscosity test.

\end{abstract}

\end{frontmatter}

\section{Introduction}\label{Section=1}
The steady incompressible Navier--Stokes equations describe the velocity and pressure fields in viscous flows.
We consider these equations on a bounded, connected polytopal domain $\Omega\subset\mathbb R^d$ ($d=2,3$) with Lipschitz boundary:
\begin{equation}\label{Problem=continuous}
	\left\{\begin{alignedat}{2}
		-\nu\Delta\bm u+(\bm u\cdot\nabla)\bm u+\nabla p&=\bm f &&\quad\text{in }\Omega,\\
		\div\bm u&=0 &&\quad\text{in }\Omega,\\
		\bm u&=\bm0 &&\quad\text{on }\partial\Omega.
	\end{alignedat}\right.
\end{equation}
Here $\bm u$ and $p$ denote the velocity and pressure, respectively.
For a given viscosity $\nu>0$ and body force $\bm f\in L^2(\Omega;\mathbb R^d)$, we analyze the diffusion-dominated regime in which $\|\bm f\|_{-1}/\nu^2$ is sufficiently small, as specified in~\eqref{Continuous=SmallData}.

To discretize \eqref{Problem=continuous} on domains with complex geometries, we consider virtual element methods (VEMs) which accommodate hanging nodes and support high-order approximation on polygonal and polyhedral meshes with possibly nonconvex elements \cite{2013L.Beirao-BasicPrincipleVEM, 2014L.Beirao-CodeVEM}.
For the Stokes problem, both conforming and nonconforming virtual element (VE) velocity--pressure pairs satisfying the discrete inf-sup condition have been developed \cite{2017L.Beirao-divergencefreeVEStokes,2020L.Veiga-3DStokesVEAndComplex,2016A.Cangiani-NCVEMStokes,2019ZhaoJikun-SINUMDivFreeNCVEMforStokes, 2021WeiHuayi-SINUMNCVEMforStokesInAnyDimensions} (see also \cite{2014L.Beirao-SINUMStreamVEFormulationforStokes, 2019L.Veiga-StokesComplexVEStream2DandNavierStokes, 2024D.Adak-MoleyVEMforNavierStokesStream, 2026LiuXin-LowestVEMforNavierStokesSmallViscosity, 2022D.Frerichs-VEMPRobustForStokes-IMA, 2022L.Veiga-CMAMEPRobustCurlVEMforStokes, 2019D.Irisarri-VEMforUnsteadtNavierStokes} for related work).
We focus on conforming velocity--pressure pairs for which the divergence of every discrete velocity belongs to the pressure space, so the discrete incompressibility condition yields an exactly divergence-free velocity approximation \cite{2017L.Beirao-divergencefreeVEStokes,2018L.VeigaSINUM-VEM4NavierStokes2D,2020L.Veiga-3DStokesVEAndComplex}.
Since functions in the VE velocity space are defined implicitly in the element interior, the viscous term, the convective term, and the right-hand side cannot in general be evaluated directly.
In the VEM of Beir{\~a}o da Veiga et~al.~\cite{2018L.VeigaSINUM-VEM4NavierStokes2D} for polygonal meshes, the local velocity space is enhanced to make the $k$-degree $L^2$-projection computable from the degrees of freedom (DoFs).
This projection is used in both the right-hand side and the convective term, with the latter also involving the $(k-1)$-degree $L^2$-projection of the velocity gradient.
The viscous term is discretized using the $k$-degree $H^1$-projection, with stabilization on the kernel of this projection.
In subsequent work, Beir{\~a}o da Veiga et~al.~\cite{2020L.Veiga-3DStokesVEAndComplex} extended this two-dimensional divergence-free VE construction to polyhedral meshes.
Both constructions~\cite{2018L.VeigaSINUM-VEM4NavierStokes2D,2020L.Veiga-3DStokesVEAndComplex} require $k\geq2$, whereas Huang and Wang~\cite{2026HuangJianguo-DivergenceVEMforNavierStokesBoundaryDoF} obtain a three-dimensional divergence-free VEM for all $k\geq1$ by using a continuous piecewise polynomial velocity trace on a triangulation of each face.
This construction allows direct evaluation of the velocity trace on the element boundary without face enhancement, but for $k\geq2$ it requires more velocity DoFs per face than the method in~\cite{2020L.Veiga-3DStokesVEAndComplex}.
In these methods, the discrete convective term uses the $k$-degree $L^2$-projection of the velocity and the $(k-1)$-degree $L^2$-projection of its gradient.
Computing these projections may require enhancing the standard local VE space or introducing additional moment DoFs~\cite{2013B.Ahmad-EnhanceVEM,2017L.Beirao-divergencefreeVEStokes,2020L.Veiga-3DStokesVEAndComplex,2023ZhangBei-NCVEMforNavierStokes,2026HuangJianguo-DivergenceVEMforNavierStokesBoundaryDoF}, which makes the element construction more complex.
Using these projections also complicates the analysis of the discrete convective term by introducing consistency errors~\cite{2018L.VeigaSINUM-VEM4NavierStokes2D}, which are even more difficult to estimate in coupled problems such as magnetohydrodynamics~\cite{2023L.Veiga-VEM3DMHDModel, 2021S.AlvarezCMAME-2DMHDandVEM, 2023L.Veiga-2DMHDandVEM}.

Recently, Zhao et~al.~\cite{2026ZhaoJikun-SFVEMPoisson} proposed a family of interpolation-based VEMs for elliptic problems on polygonal and polyhedral meshes.
These methods use the VE DoFs to construct continuous piecewise polynomial interpolants on a simplicial subdivision of each element and then evaluate the bilinear form of the weak problem directly on these interpolants, as in a standard finite element discretization.
Building on this idea, Zhu et~al.~\cite{SFVEMStokes} developed conforming and nonconforming VEMs for the Stokes equations, which yield velocity approximations that are globally divergence-free in the conforming case and elementwise divergence-free in the nonconforming case.
Although constructing the interpolant requires a simplicial subdivision of each polytopal element, using it in the discrete formulation offers the following advantages:
\begin{itemize}
    \item No additional stabilization term is needed. The interpolant is constructed to be uniformly equivalent to the VE function in the relevant norm, so the discrete scheme is obtained by evaluating the bilinear form directly on the interpolants.
    \item No additional global DoFs are needed, and global assembly uses the connectivity of the original polytopal mesh. Unlike a finite element method on the entire subdivided mesh, the interpolation-based VEM uses each simplicial subdivision only for local interpolation and integration, with all coefficients of the local interpolant determined by the standard VE DoFs. 
    \item The element stiffness matrix can be assembled from the interpolation matrix and the standard finite element stiffness matrix on the local subdivision~\cite{SFVEMStokes}. The interpolation matrix uses the standard $k$-degree $H^1$- and $L^2$-projections, while the finite element stiffness matrix can be assembled using affine maps from the reference simplex.
\end{itemize}
In the conforming VEMs of~\cite{SFVEMStokes,2018L.VeigaSINUM-VEM4NavierStokes2D,2020L.Veiga-3DStokesVEAndComplex}, however, computing the full $k$-degree $L^2$-projection of the velocity requires higher-order moments that are not directly available from the DoFs.
These methods use enhancement conditions on the local velocity space to recover the missing moments and evaluate the projection by decomposing each vector test polynomial into a gradient and a complementary component (see~\cite[Section~4.3]{2019F.Dassi-BricksVEM2D} for polygonal elements).
These steps complicate the theoretical analysis and numerical implementation.

In this paper, we develop a conforming interpolation-based VEM for the steady Navier--Stokes equations in two and three dimensions.
For fixed $k\geq2$, we retain the macro Lagrange spaces and their DoFs from the conforming Stokes construction~\cite{SFVEMStokes}, but replace the full $k$-degree $L^2$-projection with the modified polynomial projection in~\eqref{Define=ModifiedProjection} to determine the moments of the interpolant on each subsimplex.
We use the interpolated velocities to discretize the viscous and skew-symmetric convective terms, while the incompressibility constraint on the virtual velocity ensures that it is exactly divergence-free.
Under the mesh and subdivision assumptions, we obtain $\mathcal{O}(h^k)$ error estimates for the velocity in the $H^1$-seminorm and for the pressure in the $L^2$-norm, provided that the small-data condition~\eqref{Continuous=SmallData} holds and the exact solution is sufficiently regular.
The main features of the method are as follows:
\begin{itemize}
    \item No enhancement is needed in two dimensions, while in three dimensions partial face enhancement suffices to make the element $H^1$-projection computable. The velocity interpolant is constructed using the standard $k$-degree $H^1$-projection and the modified polynomial projection, which is computed from the $H^1$-projection and the available velocity moments through degree $k-2$.
    \item No additional $L^2$-projections are needed to assemble the convective term. On each subsimplex, the skew-symmetric trilinear form is evaluated directly using the velocity interpolants and their gradients. Since the continuous and discrete equations use the same trilinear form, its continuity gives a direct estimate of the convective error.
    \item The numerical tests indicate that our method generally requires less assembly time than the standard conforming VEM and is more robust to mesh anisotropy and decreasing viscosity. In the boundary-layer test with $k=2$ and equal numbers of global DoFs, assembly takes about one quarter as long on all three meshes, and the velocity and pressure errors are over two orders of magnitude smaller on the most anisotropic mesh (Table~\ref{Table=Numerics=VEMComparison}). In the low-viscosity test at $\nu=10^{-4}$, the Picard iteration on the finer mesh converges for our method, while the standard VEM iteration stops before reaching the prescribed tolerance (Table~\ref{Table=Numerics=LowViscosityComparisonFine}).
\end{itemize}

The remainder of the paper is organized as follows.
Section~\ref{Section=2} introduces the continuous problem, the mesh assumptions, and the macro finite element spaces.
Section~\ref{Section=3} defines the local VE spaces, specifies the properties required of the local interpolation operator, and verifies these properties for the macro interpolants constructed in two and three dimensions.
Section~\ref{Section=4} presents the discrete scheme and establishes well-posedness, error estimates, and convergence of the Picard iteration.
Section~\ref{Section=Numerics} reports convergence tests in two and three dimensions and compares the proposed method with the standard conforming VEM in a boundary-layer test and a low-viscosity test.

\section{Preliminaries}\label{Section=2}
We introduce the notation and polynomial projections, recall the weak formulation and basic estimates for the continuous problem, and specify the mesh assumptions and macro finite element spaces used in the construction.

\subsection{Notation}
For a bounded domain $D\subset\mathbb R^d$, $d=2,3$, and a nonnegative integer $s$, we use the Sobolev spaces $H^s(D)$ and $H^s(D;\mathbb R^d)$. 
These spaces are endowed with the norm $\|\cdot\|_{s,D}$ and the seminorm $|\cdot|_{s,D}$, with the convention $|\cdot|_{0,D}=\|\cdot\|_{0,D}$, while the notation $(\cdot,\cdot)_{D}$ is utilized to denote the usual $L^2(D)$ (or $L^2(D;\mathbb R^d)$) inner product. Let $H_0^s(D)$ be the closure of $\mathcal C_0^{\infty}(D)$ with respect to the norm $\|\cdot\|_{s,D}$, and $L_0^2(D)$ consist of all functions in $L^2(D)$ with zero mean value. 
We use the dual norm
\begin{equation*}
	\|\bm f\|_{-1,D}=\sup_{\bm 0\ne\bm w\in H_0^1(D;\mathbb R^d)}
	\frac{|\langle \bm f,\bm w \rangle_D|}{|\bm w|_{1,D}}.
\end{equation*}
Here $\langle\cdot,\cdot\rangle_D$ denotes the duality pairing on $D$. We omit the domain subscript when $D=\Omega$, and use $C$ (or $C_1,C_2,\ldots$) for a generic positive constant whose value may change from place to place but is independent of the mesh size and of $\nu$. We write $a\lesssim b$ if $a\leq Cb$, and $a\eqsim b$ if both $a\lesssim b$ and $b\lesssim a$.

For a vector-valued function $\bm w=(w_i)_{1\leq i \leq d}$, the divergence and gradient are defined by
\begin{equation*}
	\div\bm w = \sum_{i=1}^{d}\tfrac{\partial w_i}{\partial x_i}, \quad
	\nabla\bm w = \left( \tfrac{\partial w_i}{\partial x_j} \right)_{1\leq i,j \leq d}.
\end{equation*}
Let $\mathbb P_k(D)$ be the space of polynomials on $D$ of total degree at most $k$, and let $\mathbb P_k(D;\mathbb R^d) = \mathbb P_k(D) \otimes \mathbb R^d$ denote the corresponding vector-valued space. The space of homogeneous polynomials of degree $k$ on $D$ is denoted by $\bar{\mathbb P}_k(D)$.  Throughout the paper, any polynomial space of negative degree is understood to be the trivial space. 
We introduce the polynomial space
\begin{equation*}
	\bm G_k^{\perp}(D) = 
	\begin{cases}
		\bm x^{\perp}\,\mathbb P_{k-1}(D), & d=2,\\
		\bm x \times \mathbb P_{k-1}(D;\mathbb R^3), & d=3,
	\end{cases}
\end{equation*}
where $\bm x=(x_1,\ldots,x_d)^{\top}$ is the position vector with the barycenter of $D$ as the origin, and $\bm x^\perp=(x_2,-x_1)^{\top}$ for $d=2$.
Let $Q_k^D$ and $Q_k^{D,\perp}$ denote the $L^2$-orthogonal projections onto $\mathbb P_k(D)$ and $\bm G_k^{\perp}(D)$, respectively.
For any $w \in H^1(D)$, its $H^1$-projection $\Pi_k^D w \in \mathbb P_k(D)$ is defined to be the unique solution of 
$$ \left\{
\begin{aligned}
	(\nabla \Pi_k^D w, \nabla q)_D &= (\nabla w, \nabla q)_D, \quad && q \in \mathbb P_k(D),\\
	(\Pi_k^D w,1)_{\partial D} &= (w,1)_{\partial D}.
\end{aligned}
\right. $$
Following~\cite{2017S.Brenner-SomeEstimatesForVEM,2024ChenChunyu-SINUMVEMNoStabilization}, we define the modified polynomial projection $\mathcal Q_k^D$ by
\begin{equation}\label{Define=ModifiedProjection}
	\mathcal Q_k^D w=\Pi_k^D w+Q_{k-2}^D(w-\Pi_k^D w),\quad w\in H^1(D).
\end{equation}
The scalar projections are applied componentwise to vector- and matrix-valued functions.
\begin{lemma}\label{Lemma=ModifiedProjection}
	For a bounded Lipschitz domain $D$ and $w\in H^1(D)$, we have
	\begin{align}
		\mathcal Q_k^D p&=p,\quad p\in\mathbb P_k(D),
		\label{Projection=Polynomial}\\
		(w-\mathcal Q_k^D w,q)_D&=0,\quad q\in\mathbb P_{k-2}(D).
		\label{Projection=Moments}
	\end{align}
	If $D$ is an element or facet satisfying the mesh regularity assumptions in Subsection~\ref{Subsection=Meshes}, then
	\begin{equation}\label{Projection=ScaledStability}
		\|\Pi_k^D w\|_{0,D}+\|\mathcal Q_k^D w\|_{0,D}\lesssim\|w\|_{0,D}+h_D|w|_{1,D},
	\end{equation}
	where $h_D$ denotes the diameter of $D$.
\end{lemma}
\begin{proof}
	The first two properties are immediate from the definition. For the last estimate, use $\|w-\Pi_k^D w\|_{0,D}\lesssim h_D|w|_{1,D}$ and the $L^2$ stability of $Q_{k-2}^D$, together with the triangle inequality.
\end{proof}

\subsection{The continuous problem}
The weak formulation of problem \eqref{Problem=continuous} reads as follows: find $(\bm u,p)\in H_0^1(\Omega;\mathbb R^d)\times L_0^2(\Omega)$ such that
\begin{equation}\label{Problem=WeakForm}
	\left\{\begin{aligned}
		a(\bm u,\bm w)+c(\bm u;\bm u,\bm w)+b(\bm w,p)&=(\bm f,\bm w), &&\bm w\in H_0^1(\Omega;\mathbb R^d),\\
		b(\bm u,q)&=0, &&q\in L_0^2(\Omega),
	\end{aligned}\right.
\end{equation}
where the bilinear and trilinear forms are defined by
\begin{align*}
	&a(\bm u,\bm w)=\nu(\nabla\bm u,\nabla\bm w),\quad b(\bm w,q)=-(\div\bm w,q),\\
	&c(\bm u;\bm v,\bm w)=\frac12((\nabla\bm v)\bm u,\bm w)-\frac12((\nabla\bm w)\bm u,\bm v).
\end{align*}
The definition of $c(\cdot;\cdot,\cdot)$ implies
\begin{equation}\label{Continuous=cSkew}
	c(\bm u;\bm v,\bm w)=-c(\bm u;\bm w,\bm v),\quad c(\bm u;\bm v,\bm v)=0.
\end{equation}
In particular, if $\div\bm u=0$, integration by parts gives
\[
c(\bm u;\bm v,\bm w)=((\nabla\bm v)\bm u,\bm w),
\quad \bm u,\bm v,\bm w\in H_0^1(\Omega;\mathbb R^d).
\]
These forms satisfy the continuity bounds \cite{1986V.Girault-FEMforNavierStokesEquations}
\begin{align}
	&|a(\bm u,\bm w)|\leq\nu|\bm u|_1|\bm w|_1, &&\bm u,\bm w\in H_0^1(\Omega;\mathbb R^d),\nonumber\\
	&|b(\bm w,q)|\leq C|\bm w|_1\|q\|_0, &&\bm w\in H_0^1(\Omega;\mathbb R^d),\ q\in L_0^2(\Omega),\nonumber\\
	&|c(\bm u;\bm v,\bm w)|\leq C_c^*|\bm u|_1|\bm v|_1|\bm w|_1, &&\bm u,\bm v,\bm w\in H_0^1(\Omega;\mathbb R^d).\label{Continuous=cBound}
\end{align}
Here $C_c^*$ is a fixed continuity constant for $c$, depending only on $\Omega$ and $d$.
Moreover, the coercivity and inf-sup conditions hold:
\begin{align*}
	a(\bm w,\bm w)&=\nu|\bm w|_1^2,\quad \bm w\in H_0^1(\Omega;\mathbb R^d),\\
	\sup_{\bm0\ne\bm w\in H_0^1(\Omega;\mathbb R^d)}\frac{b(\bm w,q)}{|\bm w|_1}&\geq\beta\|q\|_0,\quad q\in L_0^2(\Omega),
\end{align*}
where $\beta>0$ depends only on $\Omega$. If $\nu$ is sufficiently large so that
\begin{equation}\label{Continuous=SmallData}
	\gamma=\frac{C_c^*\|\bm f\|_{-1}}{\nu^2}<1,
\end{equation}
then the solution $(\bm u,p)\in H_0^1(\Omega;\mathbb R^d)\times L_0^2(\Omega)$ is unique. Moreover, the velocity satisfies
\begin{equation}\label{Continuous=Energy}
	|\bm u|_1\leq \nu^{-1}\|\bm f\|_{-1}.
\end{equation}
Finally, we introduce the kernel space
\begin{equation*}
	\bm Z=\{\bm w\in H_0^1(\Omega;\mathbb R^d);\, b(\bm w,q)=0,\, q\in L_0^2(\Omega)\}
	=\{\bm w\in H_0^1(\Omega;\mathbb R^d);\,\div\bm w=0\}.
\end{equation*}

\subsection{Meshes}\label{Subsection=Meshes}
Let $\mathcal T_h$ be a conforming polytopal partition of $\Omega$ into polygons for $d=2$ or polyhedra for $d=3$. For $r=0,\ldots,d$, let $\Delta_r(\mathcal T_h)$ denote the set of its $r$-dimensional mesh entities, with $\Delta_d(\mathcal T_h)=\mathcal T_h$. Thus $\Delta_0$ denotes vertices, $\Delta_1$ edges, and $\Delta_2$ two-dimensional faces. The subscript always denotes geometric dimension.

For each polytope $K\in\mathcal T_h$, let $h_K$ denote its diameter and $\bm n_K$ the unit outward normal vector on $\partial K$. 
We denote the elementwise $L^2$- and $H^1$-projections on $\mathcal T_h$ by $Q_k^h$ and $\Pi_k^h$, respectively, with $(Q_k^h w)|_K=Q_k^K(w|_K)$ and $(\Pi_k^h w)|_K=\Pi_k^K(w|_K)$ for each $K\in\mathcal T_h$.
We denote the broken $H^1$-seminorm by $|\cdot|_{1,h}$.
For $r=0,\ldots,d-1$, we denote by $\Delta_r(K)$ the set of all $r$-dimensional faces of the polytope $K$, and for convenience we set $\Delta_d(K)=\{K\}$. 
We assume that there exists a positive constant $\rho$ such that every $K \in \mathcal T_h$ is star-shaped with respect to a disc/ball of radius at least $\rho h_K$, 
and every edge $e \in \Delta_1(K)$ satisfies $|e| \ge \rho h_K$. For $d=3$, each face $F\in\Delta_{d-1}(K)$ is star-shaped with respect to the regularity parameter $\rho$ in the same sense. 

Under this mesh assumption, there exists a family of simplicial subdivisions $\{\mathcal T_K\}_{K\in\mathcal T_h}$ satisfying the following conditions:
\begin{itemize}
	\item The simplices are uniformly shape-regular, and $h_T\eqsim h_K$ for all $T\in\mathcal T_K$ and $K\in\mathcal T_h$.
	\item For any neighboring polytopes $K,K'\in\mathcal T_h$, the subdivisions $\mathcal T_K$ and $\mathcal T_{K'}$ match on their common interface.
\end{itemize}
All bounds and constants are uniform with respect to $K$ and the mesh size. 
For convenience, we assume that the edges of $K$ are preserved in the subdivision $\mathcal T_K$, i.e., no edge of $K$ is further subdivided. In two dimensions, $\mathcal T_K$ can be constructed by connecting the center of the star-shapedness disc to the vertices of $K$. In three dimensions, each face is first triangulated by connecting the center of its star-shapedness disc to its vertices; the resulting triangles are then connected to the center of the star-shapedness ball of $K$.

Let $\Delta_r(T)$ denote the set of all $r$-dimensional faces of the simplex $T$ for $r=0,\ldots,d-1$. For simplicity, set $\Delta_d(T) = \{T\}$.
Moreover, we define the global sets associated with the subdivision:
$$ \Delta_r(\mathcal T_K) = \bigcup_{T \in \mathcal T_K} \Delta_r(T), \quad r=0,\ldots,d-1. $$
We separate the entities into boundary and interior parts and define the corresponding sets as
\[ \Delta_r^{\partial}(\mathcal T_K) = \{F\in\Delta_r(\mathcal T_K);\, F\subset\partial K\}, \quad \Delta_r^{I}(\mathcal T_K) = \Delta_r(\mathcal T_K) \setminus \Delta_r^{\partial}(\mathcal T_K),\quad r=0,\ldots,d-1. \]
For each polygonal face $F$ of $K$, let $\mathcal T_F$ denote the triangulation induced by $\mathcal T_K$ on $F$, with boundary and interior entities defined relative to $F$.

\subsection{Macro finite element spaces}\label{Subsection=MacroFiniteElementSpaces}
Let $T\subset\mathbb R^d$ be a $d$-simplex. For $k\geq 1$ and a nondecreasing multi-index $\Lambda=(\Lambda_1,\ldots,\Lambda_d)\in\mathbb N_0^d$, define the local polynomial space
\begin{equation*}
	\mathbb P_k^\Lambda(T)=\Big\{w\in\mathbb P_{k+\Lambda_d}(T);\, w|_F\in\mathbb P_{k+\Lambda_r}(F),\ F\in\Delta_r(T),\ r=1,\ldots,d-1\Big\}.
\end{equation*}
The following vertex values and moments form a unisolvent set of DoFs for $\mathbb P_k^\Lambda(T)$:
\begin{align*}
	& w(\delta),\quad \delta\in\Delta_0(T),\\
	& (w,q)_F,\quad q\in\mathbb P_{m_r}(F),\quad F\in\Delta_r(T),\quad r=1,\ldots,d,
\end{align*}
where $m_r=k+\Lambda_r-r-1$. On a triangle, $\Lambda=(0,1)$ prescribes degree bounds of $k$ on the edges and $k+1$ on the triangle. On a tetrahedron, $\Lambda=(0,1,2)$ retains the same edge bound and gives bounds of $k+1$ on the faces and $k+2$ on the tetrahedron. Unisolvence on the reference simplex and affine scaling give the following equivalence on $T$.

\begin{lemma}\label{Lemma=MacroDataScaling}
	For $T\in\mathcal T_K$ and $w\in\mathbb P_k^\Lambda(T)$, we have
	\begin{equation}\label{Macro=ScaledData}
		\|w\|_{0,T}^2\eqsim h_T^d\sum_{\delta\in\Delta_0(T)}|w(\delta)|^2+\sum_{r=1}^{d}h_T^{d-r}\sum_{F\in\Delta_r(T)}\|Q_{m_r}^F w\|_{0,F}^2.
	\end{equation}
\end{lemma}

Assembling the local spaces continuously over $\mathcal T_K$ gives the scalar macro space
\begin{equation*}
	\mathbb P_k^\Lambda(\mathcal T_K)=\Big\{w\in C^0(K);\, w|_T\in\mathbb P_k^\Lambda(T),\ T\in\mathcal T_K\Big\},
\end{equation*}
with vector-valued space $\mathbb P_k^\Lambda(\mathcal T_K;\mathbb R^d)=\mathbb P_k^\Lambda(\mathcal T_K)\otimes\mathbb R^d$. 
Summing \eqref{Macro=ScaledData} over $T\in\mathcal T_K$ and applying polynomial inverse estimates to the interior data and the boundary trace yields the following bound on $K$.

\begin{lemma}\label{Lemma=MacroDataBound}
	Let $w\in\mathbb P_k^\Lambda(\mathcal T_K)$ and $p_k,q_k\in\mathbb P_k(K)$. Assume that $p_k$ prescribes the interior skeleton DoFs of $w$, while $q_k$ prescribes its moments on each simplex $T\in\mathcal T_K$:
	\begin{align*}
		&w(\delta)=p_k(\delta), &&\delta\in\Delta_0^I(\mathcal T_K),\\
		&(w-p_k,v)_F=0, &&v\in\mathbb P_{m_r}(F),\ F\in\Delta_r^I(\mathcal T_K),\quad r=1,\ldots,d-1,\\
		&(w-q_k,v)_T=0, &&v\in\mathbb P_{m_d}(T),\ T\in\mathcal T_K.
	\end{align*}
	Then
	\begin{equation}\label{Macro=DataBound}
		\|w\|_{0,K}\lesssim\|p_k\|_{0,K}+\|q_k\|_{0,K}+h_K^{1/2}\|w\|_{0,\partial K}.
	\end{equation}
\end{lemma}

\section{Local VE spaces and macro interpolation}\label{Section=3}
We define the local VE spaces and establish the estimates needed to construct the macro interpolants.
We then give the two- and three-dimensional constructions and prove polynomial preservation, moment preservation, and norm equivalence.

\subsection{VE spaces and local estimates} \label{Subsection=VirtualElements}
Let $K\in\mathcal T_h$ and $k\geq 2$. In two dimensions, we set $\mathbb B_k(F)=\mathbb P_k(F)$ on each edge $F$ of $K$. In three dimensions, we use the following partially enhanced space on each face $F$ of $K$:
\begin{equation}\label{Define=FaceSpace}
	\mathbb B_k(F)=\Big\{w\in H^1(F);\, \Delta_F w\in\mathbb P_{k-1}(F),\ w|_e\in\mathbb P_k(e),\ e\in\Delta_1(F),\ (w-\Pi_k^F w,q)_F=0,\ q\in\overline{\mathbb P}_{k-1}(F)\Big\},
\end{equation}
where $\Delta_F$ and $\nabla_F$ denote the Laplacian and gradient in the plane of $F$, respectively.
We set $\mathbb B_k(F;\mathbb R^d)=\mathbb B_k(F)\otimes\mathbb R^d$.
Following the construction of the Stokes-type VEs in~\cite{2017L.Beirao-divergencefreeVEStokes,2020L.Veiga-3DStokesVEAndComplex}, we define the local space on $K$ by
\begin{align}\label{Define=CVE:revised}
	\bm W_k^{\mathrm c}(K)=\Big\{ & \bm w\in H^1(K;\mathbb R^d);\, \bm w|_{\partial K}\in H^1(\partial K;\mathbb R^d),\ \bm w|_F\in\mathbb B_k(F;\mathbb R^d),\ F\in\Delta_{d-1}(K),\nonumber\\
	& \div\bm w\in\mathbb P_{k-1}(K),\ -\Delta\bm w-\nabla s\in\bm G_{k-2}^{\perp}(K)\ \text{for some }s\in L_0^2(K)\Big\}.
\end{align}
The local spaces satisfy $\mathbb P_k(F)\subseteq\mathbb B_k(F)$ and $\mathbb P_k(K;\mathbb R^d)\subseteq\bm W_k^{\mathrm c}(K)$.
The DoFs are given by
\begin{align*}
	& \bm w(\delta), && \delta\in\Delta_0(K),\\
	& (\bm w,\bm q)_F, && \bm q\in\mathbb P_{k-2}(F;\mathbb R^d),\quad F\in\Delta_r(K),\quad r=1,\ldots,d.
\end{align*}

\begin{lemma}\label{Lemma=Computability}
	From the DoFs of $\bm w\in\bm W_k^{\mathrm c}(K)$, we can compute its edge traces, its element projections $\Pi_k^K\bm w$ and $\mathcal Q_k^K\bm w$, and its divergence $\div\bm w$. In three dimensions, we can also compute $\Pi_k^F\bm w$, $Q_{k-1}^F\bm w$ and $\mathcal Q_k^F\bm w$ on each face $F$ of $K$.
\end{lemma}
\begin{proof}
	To compute $\Pi_k^K\bm w$, we need the moments of $\bm w$ up to degree $k-1$ on each facet of $K$. The vertex values and edge moments determine the polynomial trace of $\bm w$ on each edge, which gives the required moments in two dimensions. In three dimensions, integration by parts on each face $F$ determines $\Pi_k^F\bm w$ from the edge traces and the given face moments. By definition, $\Pi_k^F\bm w$ and the face moments through degree $k-2$ determine $\mathcal Q_k^F\bm w$. The enhancement condition then supplies the missing moments of degree $k-1$ and thus determines $Q_{k-1}^F\bm w$.
	Integration by parts on $K$ gives
	\begin{equation*}
		(\nabla\bm w,\nabla\bm q)_K=-(\bm w,\Delta\bm q)_K+(\bm w,\nabla\bm q\,\bm n_K)_{\partial K},\quad \bm q\in\mathbb P_k(K;\mathbb R^d).
	\end{equation*}
	The first term uses only the prescribed element moments through degree $k-2$, and the second uses the facet moments obtained above. These data also give the boundary mean and hence determine $\Pi_k^K\bm w$, which together with the prescribed element moments determines $\mathcal Q_k^K\bm w$. For the divergence, we have
	\begin{equation*}
		(\div\bm w,q)_K=-(\bm w,\nabla q)_K+(\bm w\cdot\bm n_K,q)_{\partial K},\quad q\in\mathbb P_{k-1}(K).
	\end{equation*}
	The right-hand side uses the same moments and thus determines $\div\bm w\in\mathbb P_{k-1}(K)$.
\end{proof}

Compared with the standard enhanced VE space in \cite{2018L.VeigaSINUM-VEM4NavierStokes2D, 2018G.Vacca-H1ConformingVEForDarcyStokes, 2023L.Veiga-VEM3DMHDModel}, our construction requires no enhancement in two dimensions and only partial face enhancement in three dimensions to compute the $H^1$-projection $\Pi_k^K$ on $K$. The available element moments do not suffice to compute the full $L^2$-projection $Q_k^K$ directly, but together with $\Pi_k^K$ they determine the modified projection $\mathcal Q_k^K$ used in the interpolation. The following lemma gives the analogue of the standard local Stokes estimate \cite{2023MengJian-StokesLikeVEProperty} for this space.
\begin{lemma}\label{Lemma=Norm=CVEqkPlusS}
	For any $\bm w_h \in \bm W_k^{\mathrm{c}}(K)$, there exist unique $\bm q_{k-2}^{\perp} \in \bm G_{k-2}^{\perp}(K)$ and $s \in L_0^2(K)$ such that
	\begin{equation*}
		-\Delta\bm w_h = \bm q_{k-2}^{\perp} + \nabla s,
	\end{equation*} 
	and
	\begin{equation}\label{Stokes=LocalResidualBound}
		h_K \|\bm q_{k-2}^{\perp}\|_{0,K} + \|s\|_{0,K} \lesssim |\bm w_h|_{1,K}.
	\end{equation}
\end{lemma}
\begin{proof}
	The definition of $\bm W_k^{\mathrm c}(K)$ gives the decomposition, which is unique since $\bm G_{k-2}^{\perp}(K)$ contains no nonzero gradient fields and $s$ has zero mean.
	Taking the curl of the local Stokes equation eliminates $\nabla s$ and gives $\operatorname{curl}\bm q_{k-2}^{\perp}=-\operatorname{curl}\Delta\bm w_h$. The interior bubble argument in \cite{2023MengJian-StokesLikeVEProperty} then yields
	\begin{equation*}
		h_K\|\bm q_{k-2}^{\perp}\|_{0,K}\lesssim|\bm w_h|_{1,K}.
	\end{equation*}
	The continuous inf-sup condition on $H_0^1(K;\mathbb R^d)\times L_0^2(K)$ and the Poincar\'e inequality give
	\begin{equation*}
		\|s\|_{0,K}\lesssim\|\nabla s\|_{-1,K}=\|\Delta\bm w_h+\bm q_{k-2}^{\perp}\|_{-1,K}\lesssim|\bm w_h|_{1,K}+h_K\|\bm q_{k-2}^{\perp}\|_{0,K}\lesssim|\bm w_h|_{1,K}.
	\end{equation*}
	Combining this estimate with the bound for $\bm q_{k-2}^{\perp}$ proves \eqref{Stokes=LocalResidualBound}.
\end{proof}

We first recall the inverse estimate on each facet $F$. It follows from polynomial scaling for $d=2$ and from the VE inverse inequality of \cite[Theorem~3.6]{2018ChenLong-ErrorAnalysisVEM} for $d=3$, since the edge traces have degree at most $k$ and the face Laplacian has degree at most $k-1$:
\begin{equation}\label{Data=InverseFace}
	|\bm w|_{1,F}\lesssim h_F^{-1}\|\bm w\|_{0,F},\quad \bm w\in\mathbb B_k(F;\mathbb R^d).
\end{equation}
The next lemma bounds $\bm w$ in terms of its boundary trace and its moments through degree $k-2$.

\begin{lemma}\label{Lemma=FaceData}
	For $F\in\Delta_{d-1}(K)$ and $\bm w\in\mathbb B_k(F;\mathbb R^d)$, we have
	\begin{equation}\label{Data=Face}
		|\bm w|_{1,F}+h_F^{-1}\|\bm w\|_{0,F}\lesssim h_F^{-1}\|Q_{k-2}^F\bm w\|_{0,F}+h_F^{-1/2}\|\bm w\|_{0,\partial F}.
	\end{equation}
\end{lemma}
\begin{proof}
	It suffices to consider a scalar $w\in\mathbb B_k(F)$. For $d=2$, the endpoint values and the moments through degree $k-2$ determine $w\in\mathbb P_k(F)$, so the bound follows by scaling from the reference interval. 
	For $d=3$, we construct a lifting that matches both the boundary trace and the moments of $w$. Let $w_0$ be the continuous piecewise $\mathbb P_k$ function on $\mathcal T_F$ with the same boundary nodal values as $w$ and zero interior nodal values. Then $w_0=w$ on $\partial F$, and scaling from the reference triangle gives
	\begin{equation}\label{Face=BoundaryLifting}
		|w_0|_{1,F}+h_F^{-1}\|w_0\|_{0,F}\lesssim h_F^{-1/2}\|w\|_{0,\partial F}.
	\end{equation} 
	Choose a triangle $\tau\in\mathcal T_F$ and let $b_\tau$ be the standard bubble function on $\tau$, extended to $F$ by
	\begin{equation*}
		b_\tau(\bm x)=0,\quad \bm x\in F\setminus\tau.
	\end{equation*}
	To match the moments without changing the trace, determine $p\in\mathbb P_{k-2}(F)$ from
	\begin{equation}\label{Face=MomentEquation}
		(b_\tau p,q)_\tau=(w-w_0,q)_F,\quad q\in\mathbb P_{k-2}(F).
	\end{equation}
	Taking $q=p$ in the moment equation, we obtain
	\begin{equation}\label{Face=MomentPolynomial}
		\|p\|_{0,F}^2\lesssim(b_\tau p,p)_\tau=(Q_{k-2}^F w-w_0,p)_F\leq\bigl(\|Q_{k-2}^F w\|_{0,F}+\|w_0\|_{0,F}\bigr)\|p\|_{0,F},
	\end{equation}
	where the first inequality follows from polynomial norm equivalence and $h_\tau\eqsim h_F$.
	By construction,
	\begin{equation*}
		\widetilde w=w_0+b_\tau p,\quad \widetilde w|_{\partial F}=w|_{\partial F},\quad Q_{k-2}^F\widetilde w=Q_{k-2}^Fw.
	\end{equation*}
	Combining the scaling estimate $|b_\tau p|_{1,\tau}\lesssim h_F^{-1}\|p\|_{0,\tau}$ with \eqref{Face=MomentPolynomial} and \eqref{Face=BoundaryLifting}, we obtain
	\begin{align}
		|\widetilde w|_{1,F}+h_F^{-1}\|\widetilde w\|_{0,F}
		&\lesssim |w_0|_{1,F}+h_F^{-1}\|w_0\|_{0,F}+h_F^{-1}\|p\|_{0,F}\nonumber\\
		&\lesssim h_F^{-1}\|Q_{k-2}^F w\|_{0,F}+h_F^{-1/2}\|w\|_{0,\partial F}.\label{Face=DataLifting}
	\end{align}

	The functions $w$ and $\widetilde w$ have the same boundary trace, so $w-\widetilde w\in H_0^1(F)$. The choice of $p$ in \eqref{Face=MomentEquation} also gives
	\begin{equation}\label{Face=MomentMatching}
		(w-\widetilde w,q)_F=0,\quad q\in\mathbb P_{k-2}(F).
	\end{equation}
	Together with the common boundary trace, \eqref{Face=MomentMatching} implies $\Pi_k^F w=\Pi_k^F\widetilde w$. Integration by parts then gives
	\begin{equation}\label{Face=EnergyComparison}
		|w|_{1,F}^2=(\nabla_F w,\nabla_F\widetilde w)_F-(\Delta_F w,w-\widetilde w)_F.
	\end{equation}
	Write $q_w=\Delta_F w=q_0+q_1$, where $q_0\in\mathbb P_{k-2}(F)$ and $q_1\in\overline{\mathbb P}_{k-1}(F)$. By \eqref{Face=MomentMatching} and the face enhancement condition in \eqref{Define=FaceSpace},
	\begin{equation}\label{Face=RemainderEstimate}
		|(\Delta_F w,w-\widetilde w)_F|=|(q_1,\Pi_k^F\widetilde w-\widetilde w)_F|\lesssim h_F\|q_1\|_{0,F}|\widetilde w|_{1,F}.
	\end{equation}
	Using the same polynomial norm equivalence as in \eqref{Face=MomentPolynomial} and integrating by parts on $\tau$, we obtain
	\begin{equation*}
		\|q_w\|_{0,F}^2\lesssim(q_w,b_\tau q_w)_\tau=-(\nabla_F w,\nabla_F(b_\tau q_w))_\tau\lesssim h_F^{-1}|w|_{1,F}\|q_w\|_{0,F}.
	\end{equation*}
	Thus
	\begin{equation}\label{Face=LaplacianBound}
		\|q_1\|_{0,F}\lesssim\|q_w\|_{0,F}\lesssim h_F^{-1}|w|_{1,F}.
	\end{equation}
	Combining \eqref{Face=RemainderEstimate} with \eqref{Face=LaplacianBound} gives
	\begin{equation*}
		|(\Delta_F w,w-\widetilde w)_F|\lesssim |w|_{1,F}|\widetilde w|_{1,F},
	\end{equation*}
	which, together with \eqref{Face=EnergyComparison}, gives
	\begin{equation*}
		|w|_{1,F}\lesssim|\widetilde w|_{1,F}.
	\end{equation*}
	The Poincar\'e inequality for $w-\widetilde w$ then yields
	\begin{equation*}
		\|w\|_{0,F}\lesssim\|\widetilde w\|_{0,F}+h_F|w-\widetilde w|_{1,F}\lesssim\|\widetilde w\|_{0,F}+h_F|\widetilde w|_{1,F}.
	\end{equation*}
	Together with \eqref{Face=DataLifting}, these estimates prove \eqref{Data=Face}.
\end{proof}

The next lemma bounds the $H^1$-seminorm and the $L^2$-norm of $\bm w$ in terms of its interior moments, divergence, and boundary trace.

\begin{lemma}\label{Lemma=CellData}
	For $\bm w\in\bm W_k^{\mathrm c}(K)$, we have
	\begin{equation}\label{Data=Cell}
		|\bm w|_{1,K}+h_K^{-1}\|\bm w\|_{0,K}\lesssim h_K^{-1}\|Q_{k-2}^{K,\perp}\bm w\|_{0,K}+\|\div\bm w\|_{0,K}+h_K^{-1/2}\|\bm w\|_{0,\partial K}.
	\end{equation}
\end{lemma}
\begin{proof}
	Summing \eqref{Data=InverseFace} over the facets and using $h_F\eqsim h_K$ gives $|\bm w|_{1,\partial K}\lesssim h_K^{-1}\|\bm w\|_{0,\partial K}$. 
	Using this boundary estimate and a bounded right inverse of the trace operator, we obtain $\widetilde{\bm w}\in H^1(K;\mathbb R^d)$ such that
	\begin{equation}\label{Data=BoundaryTrace}
		\widetilde{\bm w}|_{\partial K}=\bm w|_{\partial K},\quad |\widetilde{\bm w}|_{1,K}+h_K^{-1}\|\widetilde{\bm w}\|_{0,K}\lesssim h_K^{-1/2}\|\bm w\|_{0,\partial K}.
	\end{equation}
	Testing the local Stokes equation with $\bm w-\widetilde{\bm w}$ and using the orthogonality of $Q_{k-2}^{K,\perp}$, we obtain
	\begin{align*}
		|\bm w|_{1,K}^2&=(\nabla\bm w,\nabla\widetilde{\bm w})_K+(\bm q_{k-2}^{\perp},Q_{k-2}^{K,\perp}\bm w-\widetilde{\bm w})_K-(s,\div(\bm w-\widetilde{\bm w}))_K\\
		&\lesssim|\bm w|_{1,K}\bigl(|\widetilde{\bm w}|_{1,K}+h_K^{-1}\|Q_{k-2}^{K,\perp}\bm w-\widetilde{\bm w}\|_{0,K}+\|\div(\bm w-\widetilde{\bm w})\|_{0,K}\bigr)\\
		&\lesssim|\bm w|_{1,K}\bigl(h_K^{-1}\|Q_{k-2}^{K,\perp}\bm w\|_{0,K}+\|\div\bm w\|_{0,K}+h_K^{-1/2}\|\bm w\|_{0,\partial K}\bigr),
	\end{align*}
	where the two inequalities follow from \eqref{Stokes=LocalResidualBound} and \eqref{Data=BoundaryTrace}, respectively. Since $\bm w-\widetilde{\bm w}\in H_0^1(K;\mathbb R^d)$, the Poincar\'e inequality gives $\|\bm w\|_{0,K}\lesssim\|\widetilde{\bm w}\|_{0,K}+h_K(|\bm w|_{1,K}+|\widetilde{\bm w}|_{1,K})$. The estimate above and \eqref{Data=BoundaryTrace} now give \eqref{Data=Cell}.
\end{proof}

\begin{corollary}
	For $\bm w\in\bm W_k^{\mathrm c}(K)$, we have the local inverse inequality
	\begin{equation}\label{Data=InverseCell}
		|\bm w|_{1,K}\lesssim h_K^{-1}\|\bm w\|_{0,K}.
	\end{equation}
\end{corollary}
\begin{proof}
	Since $\div\bm w\in\mathbb P_{k-1}(K)$, integration by parts and polynomial inverse and trace estimates give
	\begin{equation*}
		\|\div\bm w\|_{0,K}\lesssim h_K^{-1}\|\bm w\|_{0,K}+h_K^{-1/2}\|\bm w\|_{0,\partial K}.
	\end{equation*}
	Substituting this estimate into \eqref{Data=Cell} and using the $L^2$-stability of $Q_{k-2}^{K,\perp}$, we obtain
	\begin{equation*}
		|\bm w|_{1,K}\lesssim h_K^{-1}\|\bm w\|_{0,K}+h_K^{-1/2}\|\bm w\|_{0,\partial K}.
	\end{equation*}
	To bound the boundary term, we use the scaled trace inequality
	\begin{equation}\label{Data=EpsilonTrace}
		h_K^{-1/2}\|z\|_{0,\partial K}\leq\varepsilon|z|_{1,K}+C_\varepsilon h_K^{-1}\|z\|_{0,K},\quad z\in H^1(K),\quad\varepsilon>0.
	\end{equation}
	Choosing $\varepsilon$ sufficiently small and absorbing the term involving $|\bm w|_{1,K}$ into the left-hand side gives \eqref{Data=InverseCell}.
\end{proof}

On each element $K\in\mathcal T_h$, the framework requires a linear interpolation operator \cite{SFVEMStokes}
\begin{equation*}
	\IkK:\bm W_k^{\mathrm c}(K)\longrightarrow\mathbb P_k^\Lambda(\mathcal T_K;\mathbb R^d)
\end{equation*}
that is computable from the local VE DoFs and satisfies the following properties.
\begin{itemize}
	\item \textbf{$k$-degree polynomial preservation}
	\begin{equation}\label{Assume=IkK=kPolynomial}
		\IkK\bm q=\bm q,\quad \bm q\in\mathbb P_k(K;\mathbb R^d).
	\end{equation}
	\item \textbf{Polynomial $\bm L^2$-orthogonality}
	\begin{equation}\label{Assume=IkK=L2orthogonality}
		(\IkK\bm w-\bm w,\bm q)_K=0,\quad \bm w\in\bm W_k^{\mathrm c}(K),\quad \bm q\in\mathbb P_{k-2}(K;\mathbb R^d).
	\end{equation}
	\item \textbf{Norm equivalence} (constants independent of $h_K$)
	\begin{equation}\label{Assume=IkK=Norm}
		|\IkK\bm w|_{m,K}\eqsim|\bm w|_{m,K},\quad \bm w\in\bm W_k^{\mathrm c}(K),\quad m=0,1.
	\end{equation}
\end{itemize}
The next two subsections specify $\Lambda$ and construct an operator satisfying these requirements in two and three dimensions, respectively.

\subsection{Macro interpolation in two dimensions}\label{Subsection=C0SFVEM2D}
In two dimensions, we take $\Lambda=(0,1)$. For $\bm w\in\bm W_k^{\mathrm c}(K)$, we retain the boundary DoFs of $\bm w$ and use $\Pi_k^K\bm w$ for the interior skeleton DoFs and $\mathcal Q_k^K\bm w$ for the moments on each subtriangle. The interpolant $\IkK\bm w\in\mathbb P_k^\Lambda(\mathcal T_K;\mathbb R^2)$ is determined by
\begin{align}
	&\IkK\bm w(\delta)=\bm w(\delta),\quad \delta\in\Delta_0^\partial(\mathcal T_K),\label{DoF=CFE2DInt=VertPar}\\
	&(\IkK\bm w-\bm w,\bm q)_e=0,\quad \bm q\in\mathbb P_{k-2}(e;\mathbb R^2),\ e\in\Delta_1^\partial(\mathcal T_K),\label{DoF=CFE2DInt=EdgePar}\\
	&\IkK\bm w(\delta)=\Pi_k^K\bm w(\delta),\quad \delta\in\Delta_0^I(\mathcal T_K),\label{DoF=CFE2DInt=VertInt}\\
	&(\IkK\bm w-\Pi_k^K\bm w,\bm q)_e=0,\quad \bm q\in\mathbb P_{k-2}(e;\mathbb R^2),\ e\in\Delta_1^I(\mathcal T_K),\label{DoF=CFE2DInt=EdgeInt}\\
	&(\IkK\bm w-\mathcal Q_k^K\bm w,\bm q)_T=0,\quad \bm q\in\mathbb P_{k-2}(T;\mathbb R^2),\ T\in\mathcal T_K.\label{DoF=CFE2DInt=Face}
\end{align}
The boundary DoFs are given directly, and both element projections are computable by Lemma~\ref{Lemma=Computability}, so these conditions define a computable linear operator.

We now verify that $\IkK$ satisfies \eqref{Assume=IkK=kPolynomial}--\eqref{Assume=IkK=Norm}. Since both $\Pi_k^K$ and $\mathcal Q_k^K$ preserve polynomials of degree at most $k$, the defining DoFs give \eqref{Assume=IkK=kPolynomial}. Summing \eqref{DoF=CFE2DInt=Face} over the subtriangles and using \eqref{Projection=Moments}, we obtain
\begin{equation*}
	(\IkK\bm w-\bm w,\bm q)_K=(\mathcal Q_k^K\bm w-\bm w,\bm q)_K=0,\quad \bm q\in\mathbb P_{k-2}(K;\mathbb R^2),
\end{equation*}
which proves \eqref{Assume=IkK=L2orthogonality}.
The matching endpoint values and edge moments give
\begin{equation}\label{Property=CVE2D=Boundary}
	(\IkK\bm w)|_{\partial K}=\bm w|_{\partial K}.
\end{equation}
Using this trace identity and the element moment condition \eqref{Assume=IkK=L2orthogonality}, we obtain by integration by parts
\begin{align}
	(\div\IkK\bm w,q)_K&=(\div\bm w,q)_K,\quad q\in\mathbb P_{k-1}(K),\label{Property=CVE2D=Div}\\
	\Pi_k^K\IkK\bm w&=\Pi_k^K\bm w,\quad \text{for }d=2.\label{Property=CVE2D=PikK}
\end{align}

We first prove the $L^2$-norm equivalence in \eqref{Assume=IkK=Norm}. The macro estimate \eqref{Macro=DataBound}, the projection bound \eqref{Projection=ScaledStability}, and the inverse and trace estimates \eqref{Data=InverseCell} and \eqref{Data=EpsilonTrace} yield
\begin{equation*}
	\|\IkK\bm w\|_{0,K}\lesssim\|\Pi_k^K\bm w\|_{0,K}+\|\mathcal Q_k^K\bm w\|_{0,K}+h_K^{1/2}\|\bm w\|_{0,\partial K}\lesssim\|\bm w\|_{0,K}.
\end{equation*}
Conversely, since $\div\bm w\in\mathbb P_{k-1}(K)$, \eqref{Property=CVE2D=Div} implies $\|\div\bm w\|_{0,K}\leq\|\div\IkK\bm w\|_{0,K}$. The preserved moments give $Q_{k-2}^{K,\perp}\bm w=Q_{k-2}^{K,\perp}\IkK\bm w$. Thus \eqref{Data=Cell}, boundary equality, and the macro inverse and trace inequalities imply
\begin{equation*}
	h_K^{-1}\|\bm w\|_{0,K}\lesssim h_K^{-1}\|Q_{k-2}^{K,\perp}\IkK\bm w\|_{0,K}+\|\div\IkK\bm w\|_{0,K}+h_K^{-1/2}\|\IkK\bm w\|_{0,\partial K}\lesssim h_K^{-1}\|\IkK\bm w\|_{0,K}.
\end{equation*}
Taking constant test functions in \eqref{Assume=IkK=L2orthogonality} gives $Q_0^K\IkK\bm w=Q_0^K\bm w$. By linearity and constant preservation,
\begin{equation*}
	\IkK\bm w-Q_0^K\IkK\bm w=\IkK(\bm w-Q_0^K\bm w).
\end{equation*}
Applying the $L^2$-norm equivalence to $\bm w-Q_0^K\bm w$ and using the inverse estimate and the Poincar\'e inequality in both spaces, we obtain
\begin{equation}\label{Reconstruction2D=H1Equivalence}
	|\bm w|_{1,K}\eqsim h_K^{-1}\|\bm w-Q_0^K\bm w\|_{0,K}\eqsim h_K^{-1}\|\IkK\bm w-Q_0^K\IkK\bm w\|_{0,K}\eqsim|\IkK\bm w|_{1,K}.
\end{equation}
This completes the proof of \eqref{Assume=IkK=Norm}.

\subsection{Macro interpolation in three dimensions}\label{Subsection=C0SFVEM3D}
In three dimensions, we first construct an interpolant on each face of $K$. For $F\in\Delta_2(K)$, we take $\Lambda=(0,1)$ and define $\IkF:\mathbb B_k(F)\to\mathbb P_k^\Lambda(\mathcal T_F)$ by the scalar versions of \eqref{DoF=CFE2DInt=VertPar}--\eqref{DoF=CFE2DInt=Face} on $\mathcal T_F$. Thus, for $w\in\mathbb B_k(F)$, we retain the boundary DoFs of $w$ and use $\Pi_k^F w$ for the interior skeleton DoFs and $\mathcal Q_k^F w$ for the moments on each subtriangle. Both face projections are computable by Lemma~\ref{Lemma=Computability}, so these data define a computable linear operator. For vector-valued functions in $\mathbb B_k(F;\mathbb R^3)$, we use the same notation $\IkF$ for the operator obtained by applying the scalar interpolant to each component.

\begin{lemma}\label{Lemma=FaceReconstruction3D}
	The face interpolant $\IkF$ preserves polynomials of degree at most $k$. For each $w\in\mathbb B_k(F)$, we have
	\begin{equation}\label{Reconstruction=FaceProjection}
		(\IkF w)|_{\partial F}=w|_{\partial F},\quad Q_{k-2}^F\IkF w=Q_{k-2}^F w,\quad \Pi_k^F\IkF w=\Pi_k^F w,
	\end{equation}
	and
	\begin{equation*}
		|\IkF w|_{m,F}\eqsim|w|_{m,F},\quad m=0,1.
	\end{equation*}
\end{lemma}
\begin{proof}
	Both $\Pi_k^F$ and $\mathcal Q_k^F$ preserve polynomials of degree at most $k$, so the defining DoFs give polynomial preservation for $\IkF$. The matching endpoint values and edge moments determine the same trace on each edge of $F$. Summing the moment conditions over the subtriangles and using \eqref{Projection=Moments}, we obtain
	\begin{equation*}
		(\IkF w-w,q)_F=(\mathcal Q_k^F w-w,q)_F=0,\quad q\in\mathbb P_{k-2}(F).
	\end{equation*}
	The trace and moment identities give $\Pi_k^F\IkF w=\Pi_k^F w$ by integration by parts.

	The macro estimate \eqref{Macro=DataBound} on $F$, the projection bound \eqref{Projection=ScaledStability}, and the face inverse and trace inequalities give
	\begin{equation*}
		\|\IkF w\|_{0,F}\lesssim\|\Pi_k^F w\|_{0,F}+\|\mathcal Q_k^F w\|_{0,F}+h_F^{1/2}\|w\|_{0,\partial F}\lesssim\|w\|_{0,F}.
	\end{equation*}
	The face estimate \eqref{Data=Face}, the trace and moment identities in \eqref{Reconstruction=FaceProjection}, and the polynomial trace inequality on the boundary subtriangles give
	\begin{equation*}
		\|w\|_{0,F}\lesssim\|Q_{k-2}^F\IkF w\|_{0,F}+h_F^{1/2}\|\IkF w\|_{0,\partial F}\lesssim\|\IkF w\|_{0,F}.
	\end{equation*}
	Since $Q_0^F\IkF w=Q_0^F w$, applying the $L^2$-norm equivalence to $w-Q_0^F w$ and using the inverse estimate and the Poincar\'e inequality gives $|\IkF w|_{1,F}\eqsim|w|_{1,F}$, as in \eqref{Reconstruction2D=H1Equivalence}.
\end{proof}

For $\bm w\in\bm W_k^{\mathrm c}(K)$, the face interpolants $\IkF(\bm w|_F)$ agree on common edges by \eqref{Reconstruction=FaceProjection} and thus define a continuous trace on $\partial K$. As in two dimensions, we use $\Pi_k^K\bm w$ for the interior skeleton DoFs and $\mathcal Q_k^K\bm w$ for the moments on each tetrahedron. With $\Lambda=(0,1,2)$, the element interpolant $\IkK\bm w\in\mathbb P_k^\Lambda(\mathcal T_K;\mathbb R^3)$ is determined by
\begin{align}
	&(\IkK\bm w)|_F=\IkF(\bm w|_F),\quad F\in\Delta_2(K),\label{DoF=CFE3DInt=Boundary}\\
	&\IkK\bm w(\delta)=\Pi_k^K\bm w(\delta),\quad \delta\in\Delta_0^I(\mathcal T_K),\label{DoF=CFE3DInt=VertIntCell}\\
	&(\IkK\bm w-\Pi_k^K\bm w,\bm q)_F=0,\quad \bm q\in\mathbb P_{k-2}(F;\mathbb R^3),\ F\in\Delta_r^I(\mathcal T_K),\ r=1,2,\label{DoF=CFE3DInt=FaceIntCell}\\
	&(\IkK\bm w-\mathcal Q_k^K\bm w,\bm q)_T=0,\quad \bm q\in\mathbb P_{k-2}(T;\mathbb R^3),\ T\in\mathcal T_K.\label{DoF=CFE3DInt=Cell}
\end{align}
These conditions define a computable operator, since the face interpolants and both element projections are computable from the VE DoFs.

We now verify \eqref{Assume=IkK=kPolynomial}--\eqref{Assume=IkK=Norm} for the three-dimensional interpolant. The face interpolants and both element projections preserve polynomials of degree at most $k$, so the defining DoFs give \eqref{Assume=IkK=kPolynomial}. Summing \eqref{DoF=CFE3DInt=Cell} over the tetrahedra in $\mathcal T_K$ and using \eqref{Projection=Moments} gives \eqref{Assume=IkK=L2orthogonality}.
On each face $F$, the trace condition \eqref{DoF=CFE3DInt=Boundary} and the moment identity in \eqref{Reconstruction=FaceProjection} give
\begin{equation}\label{Property=CVE3D=FaceMoments}
	(\IkK\bm w-\bm w,\bm q)_F=0,\quad \bm q\in\mathbb P_{k-2}(F;\mathbb R^3),\quad F\in\Delta_2(K).
\end{equation}
Summing the squared $L^2$-norm equivalences of Lemma~\ref{Lemma=FaceReconstruction3D} over the faces of $K$, we obtain
\begin{equation}\label{Reconstruction=TraceControl}
	\|\IkK\bm w\|_{0,\partial K}\eqsim\|\bm w\|_{0,\partial K}.
\end{equation}
Combining this with \eqref{Macro=DataBound}, \eqref{Projection=ScaledStability}, and the inverse and trace estimates on $K$, we obtain
\begin{equation*}
	\|\IkK\bm w\|_{0,K}
	\lesssim\|\Pi_k^K\bm w\|_{0,K}+\|\mathcal Q_k^K\bm w\|_{0,K}+h_K^{1/2}\|\IkK\bm w\|_{0,\partial K}
	\lesssim\|\bm w\|_{0,K}.
\end{equation*}
Since $\nabla\div\bm w\in\mathbb P_{k-2}(K;\mathbb R^3)$, integration by parts and the element moment identity \eqref{Assume=IkK=L2orthogonality} give
\begin{align*}
	\|\div\bm w\|_{0,K}^2&=-(\bm w,\nabla\div\bm w)_K+(\bm w\cdot\bm n_K,\div\bm w)_{\partial K}\\
	&=-(\IkK\bm w,\nabla\div\bm w)_K+(\bm w\cdot\bm n_K,\div\bm w)_{\partial K}.
\end{align*}
Polynomial inverse and trace inequalities, followed by \eqref{Reconstruction=TraceControl} and the macro trace inequality, imply
\begin{equation*}
	\|\div\bm w\|_{0,K}\lesssim h_K^{-1}\|\IkK\bm w\|_{0,K}+h_K^{-1/2}\|\bm w\|_{0,\partial K}\lesssim h_K^{-1}\|\IkK\bm w\|_{0,K}.
\end{equation*}
Together with $Q_{k-2}^{K,\perp}\bm w=Q_{k-2}^{K,\perp}\IkK\bm w$, the local estimate \eqref{Data=Cell} now gives $\|\bm w\|_{0,K}\lesssim\|\IkK\bm w\|_{0,K}$.
Since $Q_0^K\IkK\bm w=Q_0^K\bm w$, the argument in \eqref{Reconstruction2D=H1Equivalence} applied to $\bm w-Q_0^K\bm w$ gives
\begin{equation*}
	|\IkK\bm w|_{1,K}\eqsim|\bm w|_{1,K}.
\end{equation*}
This proves \eqref{Assume=IkK=Norm}.

\section{Interpolation-based VEM for the Navier--Stokes equations}\label{Section=4}
For $d=2,3$ and $k\geq2$, we use the velocity interpolant from Section~\ref{Section=3} to evaluate the viscous and convective forms and retain the divergence form $b$ for the velocity--pressure coupling.
Compared with the formulation in \cite{2018L.VeigaSINUM-VEM4NavierStokes2D, 2026HuangJianguo-DivergenceVEMforNavierStokesBoundaryDoF}, this construction avoids the stabilization term in the viscous form and the two $L^2$-projections used in the convective form, one of degree $k$ for the velocity and the other of degree $k-1$ for its gradient.
This can simplify the analysis and assembly of the discrete scheme.

\subsection{The stabilization-free scheme} \label{Subsection=Formulation}
We define the global velocity and pressure spaces by
\begin{align*}
\bm W_h&=\{\bm w_h\in H_0^1(\Omega;\mathbb R^d);\, \bm w_h|_K\in\bm W_k^{\mathrm c}(K),\ K\in\mathcal T_h\},\\
Q_h&=\{q_h\in L_0^2(\Omega);\, q_h|_K\in\mathbb P_{k-1}(K),\ K\in\mathcal T_h\}.
\end{align*}
For $\bm w_h\in\bm W_h$, define $(\Ikh\bm w_h)|_K=\IkK(\bm w_h|_K)$ on each $K\in\mathcal T_h$.
The trace conditions \eqref{Property=CVE2D=Boundary} and \eqref{DoF=CFE3DInt=Boundary} ensure that $\Ikh\bm w_h\in H_0^1(\Omega;\mathbb R^d)$, and the local norm equivalence \eqref{Assume=IkK=Norm} gives
\begin{equation}\label{Global=ReconstructionBounds}
	|\Ikh\bm w_h|_m\eqsim|\bm w_h|_m,\quad \bm w_h\in\bm W_h,\quad m=0,1.
\end{equation}

The stabilization-free scheme seeks $(\bm u_h,p_h)\in\bm W_h\times Q_h$ such that
\begin{equation}\label{Problem=Discrete}
\left\{\begin{aligned}
a(\Ikh\bm u_h,\Ikh\bm w_h)+c(\Ikh\bm u_h;\Ikh\bm u_h,\Ikh\bm w_h)+b(\bm w_h,p_h)&=(\bm f,\Ikh\bm w_h), &&\bm w_h\in\bm W_h,\\
b(\bm u_h,q_h)&=0, &&q_h\in Q_h,
\end{aligned}\right.
\end{equation}
On each element $K$, the viscous and convective terms are assembled by integration over the simplices of $\mathcal T_K$, while the pressure coupling is evaluated exactly from the polynomial divergence of the VE functions on $K$.
Since $\div\bm W_h\subset Q_h$, the discrete kernel is
\begin{equation*}
	\bm Z_h=\{\bm w_h\in\bm W_h;\, b(\bm w_h,q_h)=0,\ q_h\in Q_h\}
	=\{\bm w_h\in\bm W_h;\, \div\bm w_h=0\}.
\end{equation*}

By the discrete inf-sup argument in \cite[Proposition~4.3 and Appendix]{2017L.Beirao-divergencefreeVEStokes}, there exists a constant $\beta_*>0$, independent of $h$, such that
\begin{equation}\label{Discrete=InfSup}
	\sup_{\bm0\ne\bm w_h\in\bm W_h}\frac{|b(\bm w_h,q_h)|}{|\bm w_h|_1}\geq\beta_*\|q_h\|_0,\quad q_h\in Q_h.
\end{equation}

\begin{theorem}\label{Theorem=WellPosed}
	Under the small-data condition \eqref{Continuous=SmallData}, problem \eqref{Problem=Discrete} has a unique solution $(\bm u_h,p_h)\in\bm Z_h\times Q_h$ satisfying
	\begin{align}
		|\bm u_h|_1&\lesssim\nu^{-1}\|\bm f\|_{-1},\label{Discrete=Energy}\\
		\|p_h\|_0&\lesssim\beta_*^{-1}\|\bm f\|_{-1}.\label{Discrete=PressureBound}
	\end{align}
\end{theorem}
\begin{proof}
For $\bm v_h\in\bm W_h$, define $T_h\bm v_h\in\bm Z_h$ by
\begin{equation}\label{Discrete=PicardMap}
	a(\Ikh T_h\bm v_h,\Ikh\bm w_h)+c(\Ikh\bm v_h;\Ikh T_h\bm v_h,\Ikh\bm w_h)=(\bm f,\Ikh\bm w_h),\quad \bm w_h\in\bm Z_h.
\end{equation}
With $\bm w_h$ in place of $T_h\bm v_h$ on the left-hand side of \eqref{Discrete=PicardMap}, the convection term vanishes by \eqref{Continuous=cSkew}.
The norm equivalence \eqref{Global=ReconstructionBounds} then gives
\begin{equation*}
	a(\Ikh\bm w_h,\Ikh\bm w_h)=\nu|\Ikh\bm w_h|_1^2\gtrsim\nu|\bm w_h|_1^2,\quad \bm w_h\in\bm Z_h.
\end{equation*}
Thus \eqref{Discrete=PicardMap} uniquely defines $T_h\bm v_h$.
Taking $\bm w_h=T_h\bm v_h$ gives $\nu|\Ikh T_h\bm v_h|_1^2=(\bm f,\Ikh T_h\bm v_h)$, and the dual norm bound yields
\begin{equation}\label{Discrete=PicardMapEnergy}
	|\Ikh T_h\bm v_h|_1\leq\nu^{-1}\|\bm f\|_{-1},\quad \bm v_h\in\bm W_h.
\end{equation}

For $\bm v_h,\bm z_h\in\bm W_h$, subtract the equations defining $T_h\bm v_h$ and $T_h\bm z_h$ in \eqref{Discrete=PicardMap} and test with $T_h\bm v_h-T_h\bm z_h$.
By \eqref{Continuous=cSkew} and \eqref{Continuous=cBound}, we have
\begin{align*}
	&\nu|\Ikh(T_h\bm v_h-T_h\bm z_h)|_1^2
	=c(\Ikh\bm z_h;\Ikh T_h\bm z_h,\Ikh(T_h\bm v_h-T_h\bm z_h))-c(\Ikh\bm v_h;\Ikh T_h\bm v_h,\Ikh(T_h\bm v_h-T_h\bm z_h))\\
	&=-c(\Ikh(\bm v_h-\bm z_h);\Ikh T_h\bm z_h,\Ikh(T_h\bm v_h-T_h\bm z_h))-c(\Ikh\bm v_h;\Ikh(T_h\bm v_h-T_h\bm z_h),\Ikh(T_h\bm v_h-T_h\bm z_h))\\
	&\leq C_c^*|\Ikh(\bm v_h-\bm z_h)|_1|\Ikh T_h\bm z_h|_1|\Ikh(T_h\bm v_h-T_h\bm z_h)|_1.
\end{align*}
Applying \eqref{Discrete=PicardMapEnergy} gives
\begin{equation}\label{Discrete=PicardMapContraction}
	|\Ikh(T_h\bm v_h-T_h\bm z_h)|_1\leq\gamma|\Ikh(\bm v_h-\bm z_h)|_1,\quad \bm v_h,\bm z_h\in\bm W_h.
\end{equation}
Since $\gamma<1$ and $\bm Z_h$ is complete in the norm $|\Ikh\cdot|_1$, Banach's fixed point theorem gives a unique $\bm u_h\in\bm Z_h$ with $T_h\bm u_h=\bm u_h$.
This fixed point solves the velocity equation on $\bm Z_h$, and \eqref{Discrete=InfSup} gives the unique pressure $p_h\in Q_h$ satisfying the momentum equation on $\bm W_h$.

At the fixed point, \eqref{Discrete=PicardMapEnergy} gives $|\Ikh\bm u_h|_1\leq\nu^{-1}\|\bm f\|_{-1}$, and \eqref{Global=ReconstructionBounds} yields \eqref{Discrete=Energy}.
The momentum equation and the continuity of $a$ and $c$ then give
\begin{equation*}
	|b(\bm w_h,p_h)|\leq\bigl(\|\bm f\|_{-1}+\nu|\Ikh\bm u_h|_1+C_c^*|\Ikh\bm u_h|_1^2\bigr)|\Ikh\bm w_h|_1\leq(2+\gamma)\|\bm f\|_{-1}|\Ikh\bm w_h|_1.
\end{equation*}
Since $\gamma<1$, \eqref{Global=ReconstructionBounds} and \eqref{Discrete=InfSup} yield \eqref{Discrete=PressureBound}.
\end{proof}

\subsection{Error estimates} \label{Subsection=ErrorEstimates}
Throughout this subsection, assume that the solution of \eqref{Problem=WeakForm} satisfies $\bm u\in H^{k+1}(\Omega;\mathbb R^d)$ and $p\in H^k(\Omega)$.
The interpolation argument in \cite{2023MengJian-StokesLikeVEProperty}, together with the polynomial preservation and norm equivalence of $\IkK$, gives the following approximation estimate.
\begin{lemma}\label{Lemma=Approximation}
For $\bm w\in H_0^1(\Omega;\mathbb R^d)\cap H^{k+1}(\Omega;\mathbb R^d)$, there exists $\bm w_I\in\bm W_h$ such that
\begin{equation}\label{Approx=Virtual}
	|\bm w-\bm w_I|_m+|\bm w-\Ikh\bm w_I|_m\lesssim h^{k+1-m}|\bm w|_{k+1},\quad m=0,1.
\end{equation}
\end{lemma}

For $\bm w\in\bm Z$, the discrete inf-sup condition \eqref{Discrete=InfSup} gives the following approximation bound in $\bm Z_h$ \cite[Chapter~II, proof of Theorem~1.1]{1986V.Girault-FEMforNavierStokesEquations}:
\begin{equation*}
	\inf_{\bm z_h\in\bm Z_h}|\bm w-\bm z_h|_1\lesssim\inf_{\bm w_h\in\bm W_h}|\bm w-\bm w_h|_1.
\end{equation*}
Combining this bound with \eqref{Approx=Virtual} and the stability of $\Ikh$ in \eqref{Global=ReconstructionBounds} gives the following result.
\begin{lemma}\label{Lemma=ZhConsistency}
For $\bm w\in\bm Z\cap H^{k+1}(\Omega;\mathbb R^d)$, there exists $\bm z_h\in\bm Z_h$ such that
\begin{equation}\label{Approx=Combined}
	|\bm w-\bm z_h|_1+|\bm w-\Ikh\bm z_h|_1\lesssim h^k|\bm w|_{k+1}.
\end{equation}
\end{lemma}

We use the kernel approximation estimate \eqref{Approx=Combined} to bound the velocity error and the discrete inf-sup condition \eqref{Discrete=InfSup} to estimate the pressure error.

\begin{theorem}\label{Theorem=ErrorEstimates}
Under the small-data condition \eqref{Continuous=SmallData}, the solution $(\bm u_h,p_h)$ of \eqref{Problem=Discrete} satisfies
\begin{align}
	|\bm u-\bm u_h|_1+|\bm u-\Ikh\bm u_h|_1&\leq\frac{C h^k}{1-\gamma}\bigl(|\bm u|_{k+1}+\nu^{-1}|p|_k\bigr),\label{Error=Velocity}\\
	\|p-p_h\|_0&\leq\frac{C h^k}{1-\gamma}\bigl(\nu|\bm u|_{k+1}+|p|_k\bigr).\label{Error=Pressure}
\end{align}
The constant $C$ is independent of $h$, $\nu$, $\gamma$, and the solution.
\end{theorem}
\begin{proof}
For $\bm w_h\in\bm W_h$, testing \eqref{Problem=WeakForm} with $\Ikh\bm w_h$ gives
\begin{equation}\label{Consistency=Exact}
	a(\bm u,\Ikh\bm w_h)+c(\bm u;\bm u,\Ikh\bm w_h)+b(\bm w_h,p)=(\bm f,\Ikh\bm w_h)+\mathcal R_h(p;\bm w_h),
\end{equation}
where $\mathcal R_h(p;\bm w_h)=b(\bm w_h,p)-b(\Ikh\bm w_h,p)$.
Since $\bm w_h-\IkK\bm w_h$ has zero mean on $K$, the Poincar\'e inequality and \eqref{Assume=IkK=Norm} give
\begin{equation*}
	\|\bm w_h-\IkK\bm w_h\|_{0,K}\lesssim h_K|\bm w_h-\IkK\bm w_h|_{1,K}\lesssim h_K|\bm w_h|_{1,K}.
\end{equation*}
Integration by parts on $\Omega$ and the moment identity \eqref{Assume=IkK=L2orthogonality} give
\begin{equation}\label{Residual=Bound}
	|\mathcal R_h(p;\bm w_h)|=\bigl|(\nabla p,\bm w_h-\Ikh\bm w_h)\bigr|=\bigl|(\nabla p-Q_{k-2}^h\nabla p,\bm w_h-\Ikh\bm w_h)\bigr|\lesssim h^k|p|_k|\bm w_h|_1.
\end{equation}

Choose $\bm v_h\in\bm Z_h$ satisfying \eqref{Approx=Combined} with $\bm w=\bm u$, and set $\bm\delta_h=\bm u_h-\bm v_h$.
Since $\div\bm\delta_h=0$, we have $b(\bm\delta_h,p_h)=b(\bm\delta_h,p)=0$.
Subtracting \eqref{Consistency=Exact} from the momentum equation in \eqref{Problem=Discrete} then gives
\begin{align}
	\nu|\Ikh\bm\delta_h|_1^2&=a(\bm u-\Ikh\bm v_h,\Ikh\bm\delta_h)+a(\Ikh\bm u_h-\bm u,\Ikh\bm\delta_h)\nonumber\\
	&=a(\bm u-\Ikh\bm v_h,\Ikh\bm\delta_h)+c(\bm u;\bm u,\Ikh\bm\delta_h)-c(\Ikh\bm u_h;\Ikh\bm u_h,\Ikh\bm\delta_h)-\mathcal R_h(p;\bm\delta_h).\label{Error=EnergyIdentity}
\end{align}
Since $T_h\bm u_h=\bm u_h$, the energy bounds \eqref{Continuous=Energy} and \eqref{Discrete=PicardMapEnergy} and the definition of $\gamma$ in \eqref{Continuous=SmallData} give
\begin{equation}\label{Error=ScaledEnergy}
	C_c^*|\bm u|_1\leq C_c^*\nu^{-1}\|\bm f\|_{-1}=\nu\gamma,\quad C_c^*|\Ikh\bm u_h|_1\leq\nu\gamma.
\end{equation}
Using $\bm u-\Ikh\bm u_h=(\bm u-\Ikh\bm v_h)-\Ikh\bm\delta_h$ and the skew-symmetry identity \eqref{Continuous=cSkew}, we obtain
\begin{align}
	&c(\bm u;\bm u,\Ikh\bm\delta_h)-c(\Ikh\bm u_h;\Ikh\bm u_h,\Ikh\bm\delta_h)\nonumber\\
	&=c(\bm u;\bm u-\Ikh\bm u_h,\Ikh\bm\delta_h)+c(\bm u-\Ikh\bm u_h;\Ikh\bm u_h,\Ikh\bm\delta_h)\nonumber\\
	&=c(\bm u;\bm u-\Ikh\bm v_h,\Ikh\bm\delta_h)+c(\bm u-\Ikh\bm v_h;\Ikh\bm u_h,\Ikh\bm\delta_h)-c(\Ikh\bm\delta_h;\Ikh\bm u_h,\Ikh\bm\delta_h)\nonumber\\
	&\leq 2\nu\gamma|\bm u-\Ikh\bm v_h|_1|\Ikh\bm\delta_h|_1+\nu\gamma|\Ikh\bm\delta_h|_1^2,\label{Error=NonlinearBound}
\end{align}
where the inequality follows from \eqref{Continuous=cBound} and \eqref{Error=ScaledEnergy}.
By \eqref{Residual=Bound} and \eqref{Global=ReconstructionBounds}, $|\mathcal R_h(p;\bm\delta_h)|\lesssim h^k|p|_k|\Ikh\bm\delta_h|_1$.
Applying Cauchy--Schwarz to the viscous term in \eqref{Error=EnergyIdentity} and using \eqref{Error=NonlinearBound} for the convective terms, we obtain
\begin{equation}\label{Error=KernelBound}
	\nu(1-\gamma)|\Ikh\bm\delta_h|_1\leq\nu(1+2\gamma)|\bm u-\Ikh\bm v_h|_1+C h^k|p|_k.
\end{equation}
The triangle inequality and \eqref{Global=ReconstructionBounds} give
\begin{equation*}
	|\bm u-\bm u_h|_1+|\bm u-\Ikh\bm u_h|_1\lesssim|\bm u-\bm v_h|_1+|\bm u-\Ikh\bm v_h|_1+|\Ikh\bm\delta_h|_1.
\end{equation*}
Using \eqref{Approx=Combined} and \eqref{Error=KernelBound} with $1+2\gamma\leq 3$ yields \eqref{Error=Velocity}.

Since $\div\bm W_h\subset Q_h$, we have $b(\bm w_h,p-Q_{k-1}^h p)=0$ for $\bm w_h\in\bm W_h$.
Subtracting \eqref{Consistency=Exact} from the momentum equation in \eqref{Problem=Discrete} and expanding the convective terms gives
\begin{equation*}
	b(\bm w_h,p_h-Q_{k-1}^h p)=a(\bm u-\Ikh\bm u_h,\Ikh\bm w_h)+c(\bm u;\bm u-\Ikh\bm u_h,\Ikh\bm w_h)+c(\bm u-\Ikh\bm u_h;\Ikh\bm u_h,\Ikh\bm w_h)-\mathcal R_h(p;\bm w_h).
\end{equation*}
Using \eqref{Continuous=cBound}, \eqref{Error=ScaledEnergy}, \eqref{Residual=Bound}, and \eqref{Global=ReconstructionBounds} in the discrete inf-sup condition \eqref{Discrete=InfSup}, we obtain
\begin{equation*}
	\beta_*\|p_h-Q_{k-1}^h p\|_0\lesssim\nu(1+2\gamma)|\bm u-\Ikh\bm u_h|_1+h^k|p|_k.
\end{equation*}
The triangle inequality, the projection estimate $\|p-Q_{k-1}^h p\|_0\lesssim h^k|p|_k$, and the velocity estimate \eqref{Error=Velocity} yield \eqref{Error=Pressure}.
\end{proof}

\begin{remark}
In the present scheme, both the viscous and convective terms are assembled on the simplicial subdivision using the same velocity interpolant. Since $\Ikh\bm w_h$ is an admissible test function in the continuous problem, the error equation involves the same trilinear form $c$ evaluated at $\bm u$ and at $\Ikh\bm u_h$, and the difference is bounded directly by \eqref{Continuous=cBound}. The standard VE formulation in \cite{2018L.VeigaSINUM-VEM4NavierStokes2D} uses a stabilized viscous form and a convective form based on polynomial projections of the velocity and its gradient. Its error analysis therefore requires a separate consistency estimate for the projected convective form~\cite[Lemma~4.3]{2018L.VeigaSINUM-VEM4NavierStokes2D}.
\end{remark}

\subsection{Convergence of the Picard iteration}
Starting from $\bm u_h^{(0)}\in\bm W_h$, we solve \eqref{Problem=Discrete} by Picard iteration. For $n\geq0$, we take $\Ikh\bm u_h^{(n)}$ as the convecting velocity and compute $(\bm u_h^{(n+1)},p_h^{(n+1)})\in\bm W_h\times Q_h$ from
\begin{equation}\label{Implementation=Picard}
	\left\{\begin{alignedat}{2}
		a(\Ikh\bm u_h^{(n+1)},\Ikh\bm w_h)+c(\Ikh\bm u_h^{(n)};\Ikh\bm u_h^{(n+1)},\Ikh\bm w_h)+b(\bm w_h,p_h^{(n+1)})
		&=(\bm f,\Ikh\bm w_h),\quad &&\bm w_h\in\bm W_h,\\
		b(\bm u_h^{(n+1)},q_h)
		&=0,\quad &&q_h\in Q_h.
	\end{alignedat}\right.
\end{equation}

Testing the momentum equation in \eqref{Implementation=Picard} with $\bm w_h\in\bm Z_h$ gives $\bm u_h^{(n+1)}=T_h\bm u_h^{(n)}$ by \eqref{Discrete=PicardMap}, and the discrete inf-sup condition \eqref{Discrete=InfSup} determines the corresponding pressure uniquely. The velocity estimate \eqref{Discrete=PicardMapEnergy} therefore gives
\begin{equation}\label{Picard=Energy}
	|\Ikh\bm u_h^{(n+1)}|_1\leq\nu^{-1}\|\bm f\|_{-1}.
\end{equation}

\begin{theorem}\label{Theorem=Picard}
Under the small-data condition \eqref{Continuous=SmallData}, the iterates converge to the unique solution $(\bm u_h,p_h)$ of \eqref{Problem=Discrete} with the following error bounds:
\begin{align}
	|\bm u_h^{(n+1)}-\bm u_h|_1&\lesssim\gamma^{n+1}|\bm u_h^{(0)}-\bm u_h|_1,\label{Picard=VelocityError}\\
	\|p_h^{(n+1)}-p_h\|_0&\lesssim\frac{\nu}{\beta_*}\gamma^{n+1}|\bm u_h^{(0)}-\bm u_h|_1.\label{Picard=PressureError}
\end{align}
\end{theorem}
\begin{proof}
Since $\bm u_h=T_h\bm u_h$, the contraction estimate \eqref{Discrete=PicardMapContraction} with $\bm v_h=\bm u_h^{(n)}$ and $\bm z_h=\bm u_h$ gives
\begin{equation}\label{Picard=Contraction}
	|\Ikh(\bm u_h^{(n+1)}-\bm u_h)|_1\leq\gamma|\Ikh(\bm u_h^{(n)}-\bm u_h)|_1.
\end{equation}
Iterating \eqref{Picard=Contraction} and then applying the norm equivalence \eqref{Global=ReconstructionBounds} gives \eqref{Picard=VelocityError}.

To estimate the pressure error, we subtract the momentum equation in \eqref{Problem=Discrete} from that in \eqref{Implementation=Picard} for an arbitrary $\bm w_h\in\bm W_h$ and obtain
\begin{align*}
	b(\bm w_h,p_h^{(n+1)}-p_h)
	&=-a(\Ikh(\bm u_h^{(n+1)}-\bm u_h),\Ikh\bm w_h)-c(\Ikh\bm u_h;\Ikh(\bm u_h^{(n+1)}-\bm u_h),\Ikh\bm w_h)\\
	&\quad-c(\Ikh(\bm u_h^{(n)}-\bm u_h);\Ikh\bm u_h^{(n+1)},\Ikh\bm w_h).
\end{align*}
Applying the continuity bound \eqref{Continuous=cBound} and using the energy estimates \eqref{Discrete=PicardMapEnergy} and \eqref{Picard=Energy}, we obtain
\begin{equation*}
	|b(\bm w_h,p_h^{(n+1)}-p_h)|\leq\nu\left((1+\gamma)|\Ikh(\bm u_h^{(n+1)}-\bm u_h)|_1+\gamma|\Ikh(\bm u_h^{(n)}-\bm u_h)|_1\right)|\Ikh\bm w_h|_1.
\end{equation*}
The discrete inf-sup condition \eqref{Discrete=InfSup}, the norm equivalence \eqref{Global=ReconstructionBounds}, and the contraction estimate \eqref{Picard=Contraction} yield
\begin{equation*}
	\|p_h^{(n+1)}-p_h\|_0\lesssim\frac{\nu}{\beta_*}\gamma|\Ikh(\bm u_h^{(n)}-\bm u_h)|_1\lesssim\frac{\nu}{\beta_*}\gamma^{n+1}|\bm u_h^{(0)}-\bm u_h|_1.
\end{equation*}
\end{proof}

\section{Numerical results}\label{Section=Numerics}
We first examine the convergence rates of the interpolated velocity and the discrete pressure for smooth manufactured solutions in two and three dimensions, with $k=2,3$. We then compare the errors and assembly times of the proposed stabilization-free VEM (SFVEM) and the standard conforming VEM for a two-dimensional boundary-layer problem, using $k=2$ on layer-adapted rectangular meshes. Finally, we compare the two methods as the viscosity decreases, with particular attention to the convergence of the Picard iteration.

\subsection{Convergence tests}\label{Subsection=Convergence}
For the convergence tests on $\Omega=(0,1)^d$ with $d=2,3$, we set $\nu=1$ and choose the exact velocity $\bm u$ and pressure $p$ as follows:
\begin{equation*}
	\psi=\prod_{j=1}^d\sin^2(\pi x_j),\quad \bm u=\begin{cases}
		(\partial_{x_2}\psi,-\partial_{x_1}\psi)^{\mathsf T}, & d=2,\\
		\nabla\times(\psi,\psi,\psi)^{\mathsf T}, & d=3,
	\end{cases}\quad p=\sin(2\pi x_1)\prod_{j=2}^d\cos(2\pi x_j).
\end{equation*}
In both dimensions, the velocity is divergence-free and vanishes on $\partial\Omega$. We obtain the body force $\bm f$ by substituting $\bm u$ and $p$ into the momentum equation in \eqref{Problem=continuous}.

\begin{figure}[H]
    \centering
    \begin{subfigure}[t]{0.24\textwidth}
        \centering
        \includegraphics[trim=70bp 43bp 50bp 28bp,clip,height=3cm]{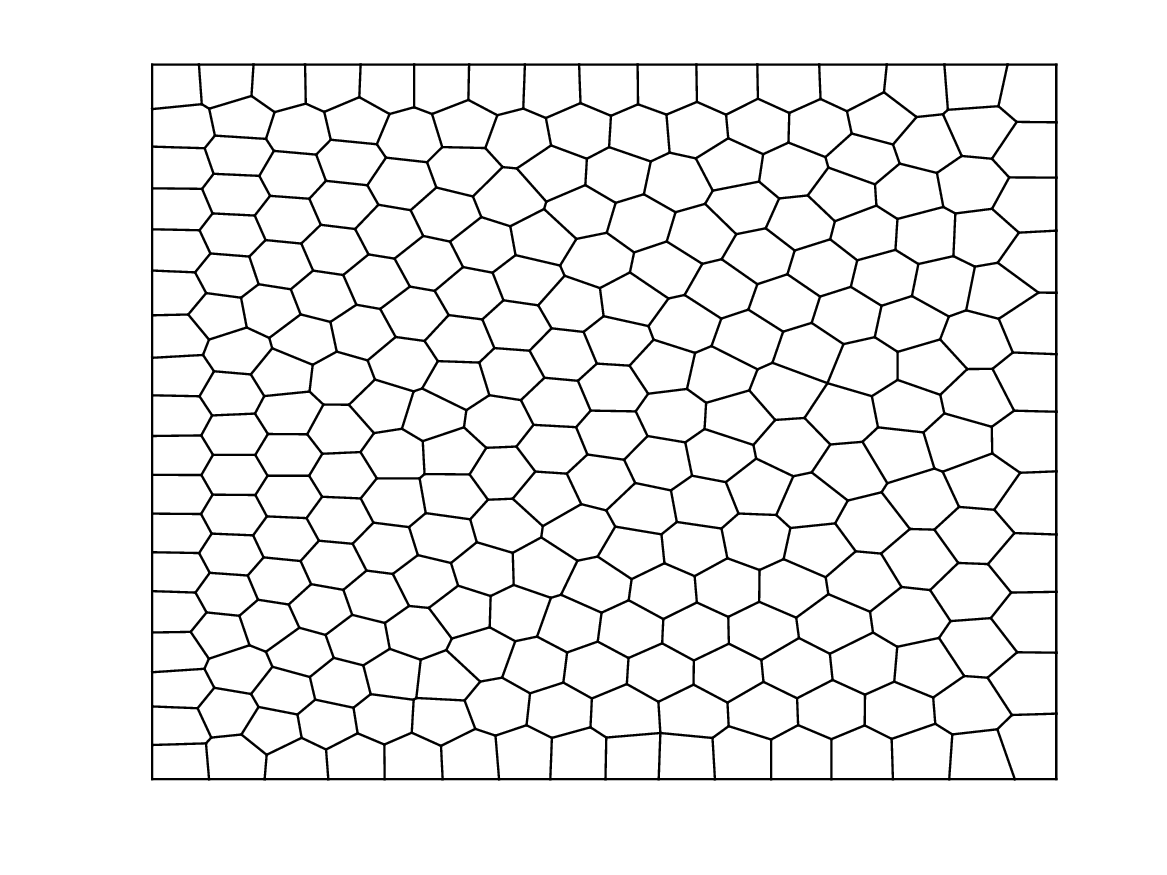}
        \caption{Voronoi mesh $\mathcal T_{h,\mathrm{2D}}^1$}
        \label{Figure=Numerics=Mesh=Voronoi}
    \end{subfigure}%
    \hfill
    \begin{subfigure}[t]{0.24\textwidth}
        \centering
        \includegraphics[trim=80bp 49bp 58bp 32bp,clip,height=3cm]{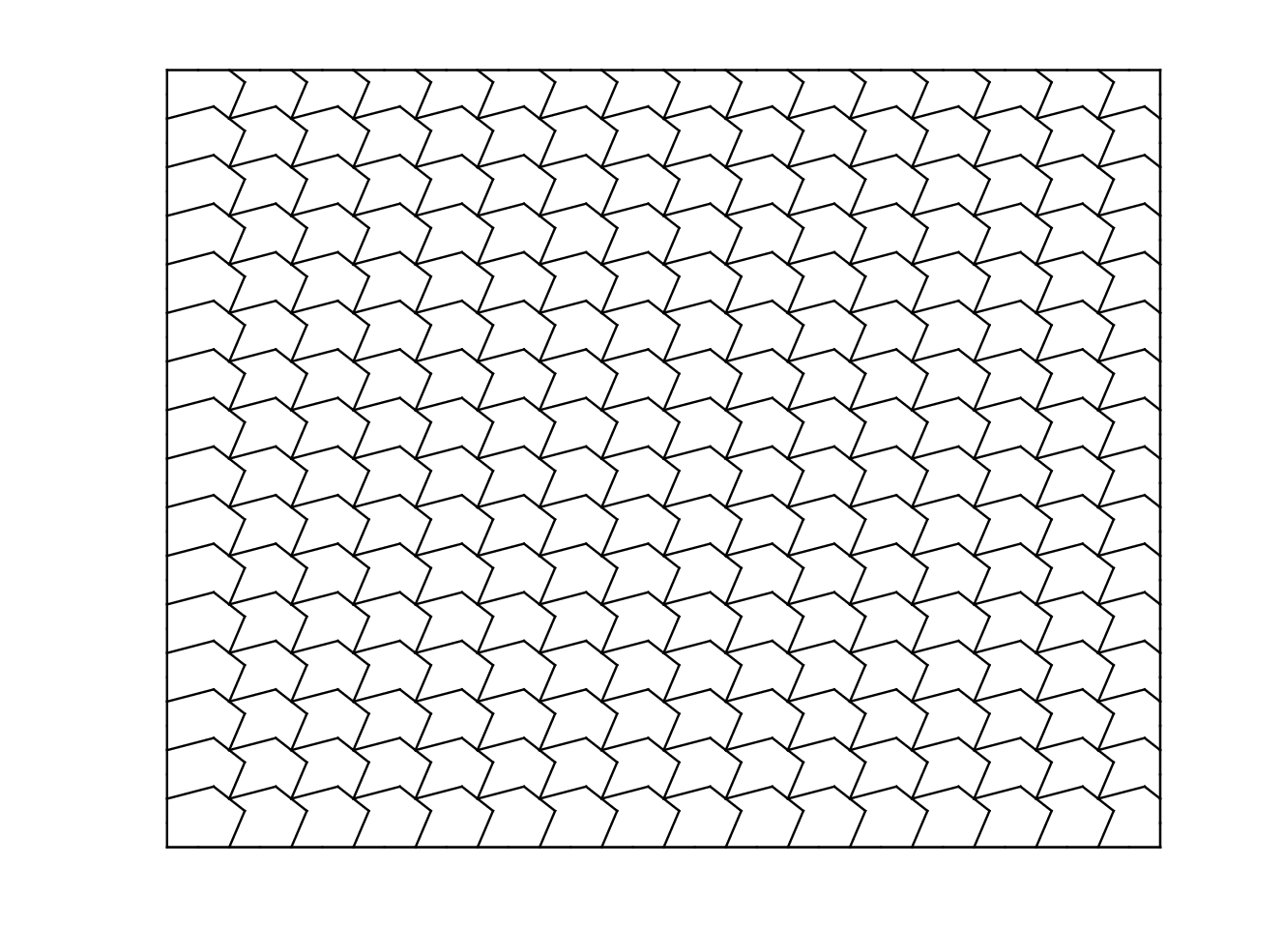}
        \caption{Nonconvex mesh $\mathcal T_{h,\mathrm{2D}}^2$}
        \label{Figure=Numerics=Mesh=Nonconvex}
    \end{subfigure}%
    \hfill
    \begin{subfigure}[t]{0.24\textwidth}
        \centering
        \includegraphics[height=3.2cm]{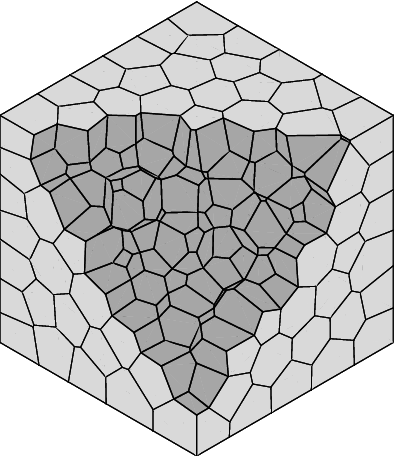}
        \caption{CVT mesh $\mathcal T_{h,\mathrm{3D}}^1$}
        \label{Figure=Numerics=Mesh=CVT}
    \end{subfigure}%
    \hfill
    \begin{subfigure}[t]{0.24\textwidth}
        \centering
        \includegraphics[height=3.2cm]{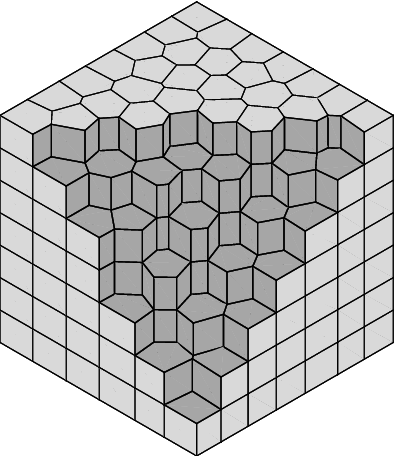}
        \caption{Prism mesh $\mathcal T_{h,\mathrm{3D}}^2$}
        \label{Figure=Numerics=Mesh=Prism}
    \end{subfigure}
    \caption{Representative two-dimensional and three-dimensional meshes used in the convergence tests.}
    \label{Figure=Numerics=Meshes}
\end{figure}

We use Voronoi meshes $\mathcal T_{h,\mathrm{2D}}^1$ and nonconvex polygonal meshes $\mathcal T_{h,\mathrm{2D}}^2$ in two dimensions. In three dimensions, we use centroidal Voronoi tessellations (CVTs) $\mathcal T_{h,\mathrm{3D}}^1$ and prismatic meshes $\mathcal T_{h,\mathrm{3D}}^2$. Each of the four sequences has five levels, and Figure~\ref{Figure=Numerics=Meshes} shows one mesh from each sequence.
For the macro interpolation, we triangulate each polygonal element in two dimensions and each polygonal face in three dimensions by joining its barycenter to its vertices. In three dimensions, each resulting face triangle forms a tetrahedron with the barycenter of the element.

\begin{figure}[H]
    \centering
    \begin{subfigure}[t]{0.49\textwidth}
        \centering
        \includegraphics[width=0.7\linewidth]{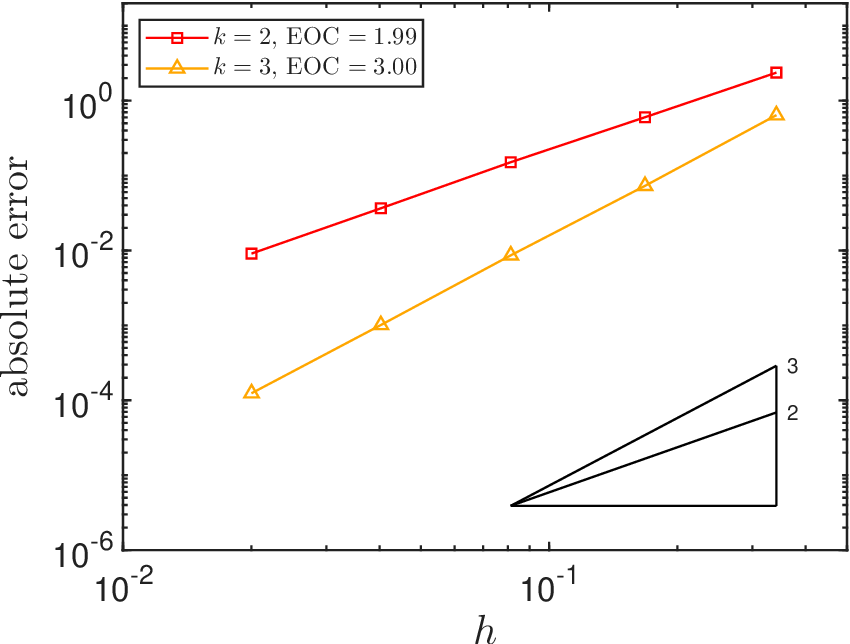}
        \caption{Voronoi mesh $\mathcal T_{h,\mathrm{2D}}^1$}
        \label{Figure=Numerics=VelocityH1=Voronoi}
    \end{subfigure}
    \hfill
    \begin{subfigure}[t]{0.49\textwidth}
        \centering
        \includegraphics[width=0.7\linewidth]{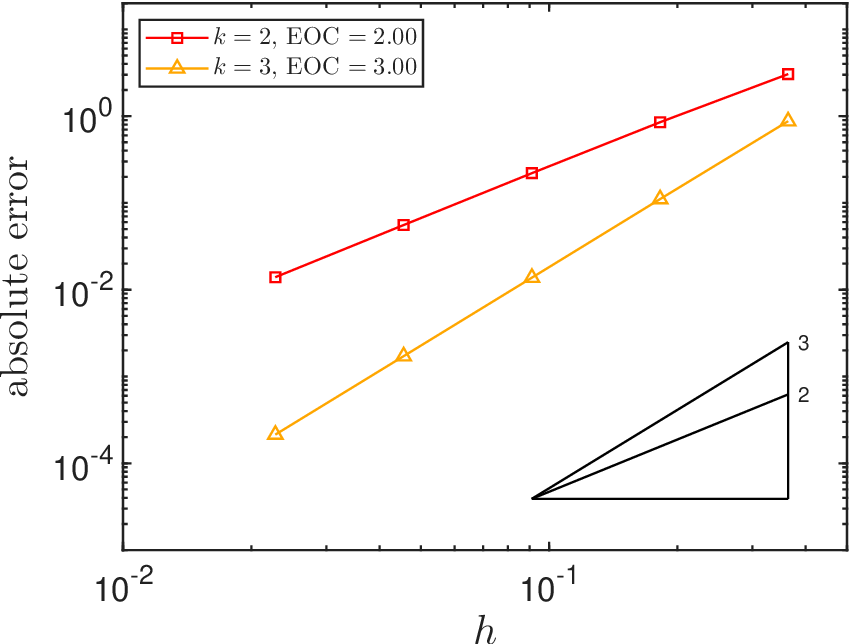}
        \caption{Nonconvex mesh $\mathcal T_{h,\mathrm{2D}}^2$}
        \label{Figure=Numerics=VelocityH1=Nonconvex}
    \end{subfigure}

    \begin{subfigure}[t]{0.49\textwidth}
        \centering
        \includegraphics[width=0.7\linewidth]{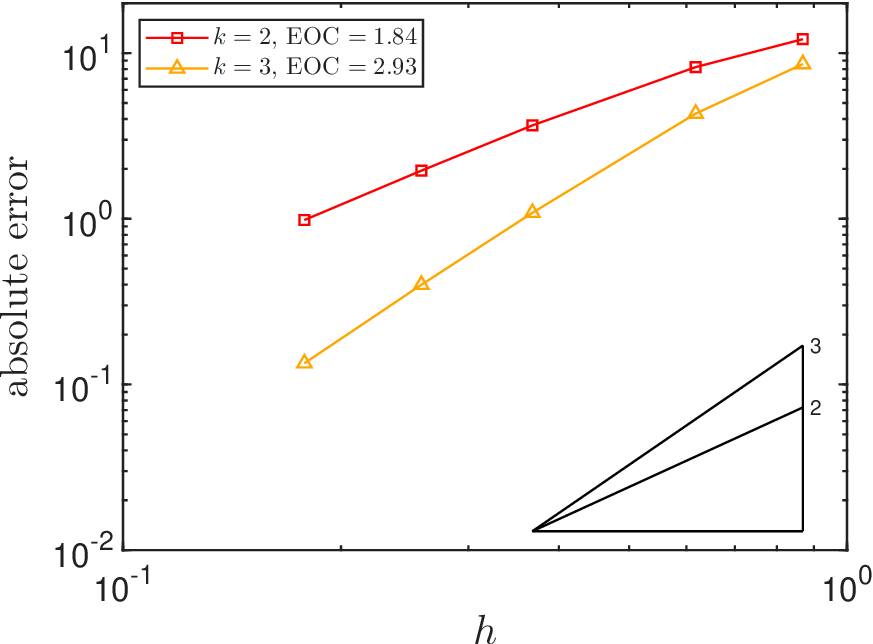}
        \caption{CVT mesh $\mathcal T_{h,\mathrm{3D}}^1$}
        \label{Figure=Numerics=VelocityH1=CVT}
    \end{subfigure}
    \hfill
    \begin{subfigure}[t]{0.49\textwidth}
        \centering
        \includegraphics[width=0.7\linewidth]{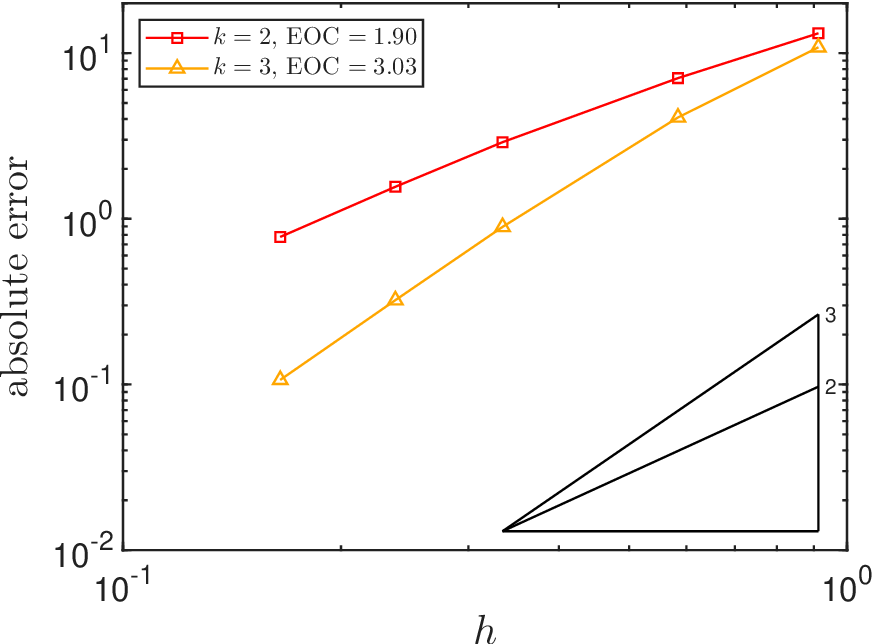}
        \caption{Prism mesh $\mathcal T_{h,\mathrm{3D}}^2$}
        \label{Figure=Numerics=VelocityH1=Prism}
    \end{subfigure}
    \caption{The velocity error $|\bm u-\Ikh\bm u_h|_1$ for the conforming SFVEM with $k=2,3$ and $\nu=1$.}
    \label{Figure=Numerics=VelocityH1}
\end{figure}

\begin{figure}[H]
    \centering
    \begin{subfigure}[t]{0.49\textwidth}
        \centering
        \includegraphics[width=0.7\linewidth]{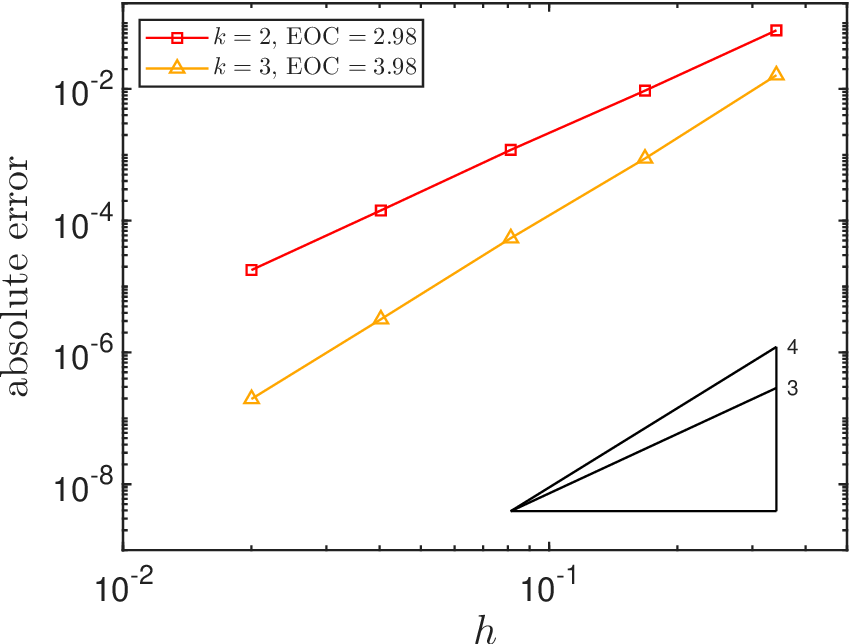}
        \caption{Voronoi mesh $\mathcal T_{h,\mathrm{2D}}^1$}
        \label{Figure=Numerics=VelocityL2=Voronoi}
    \end{subfigure}
    \hfill
    \begin{subfigure}[t]{0.49\textwidth}
        \centering
        \includegraphics[width=0.7\linewidth]{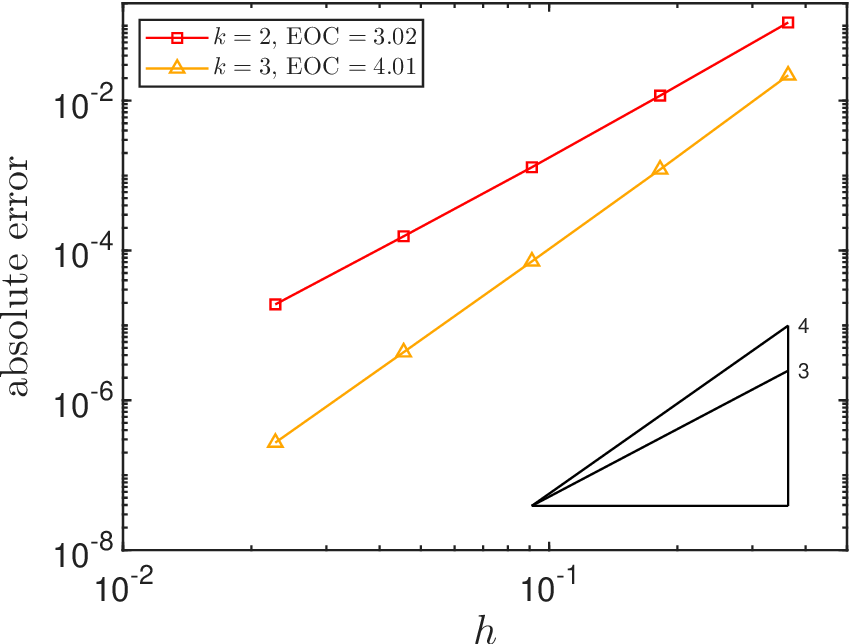}
        \caption{Nonconvex mesh $\mathcal T_{h,\mathrm{2D}}^2$}
        \label{Figure=Numerics=VelocityL2=Nonconvex}
    \end{subfigure}

    \begin{subfigure}[t]{0.49\textwidth}
        \centering
        \includegraphics[width=0.7\linewidth]{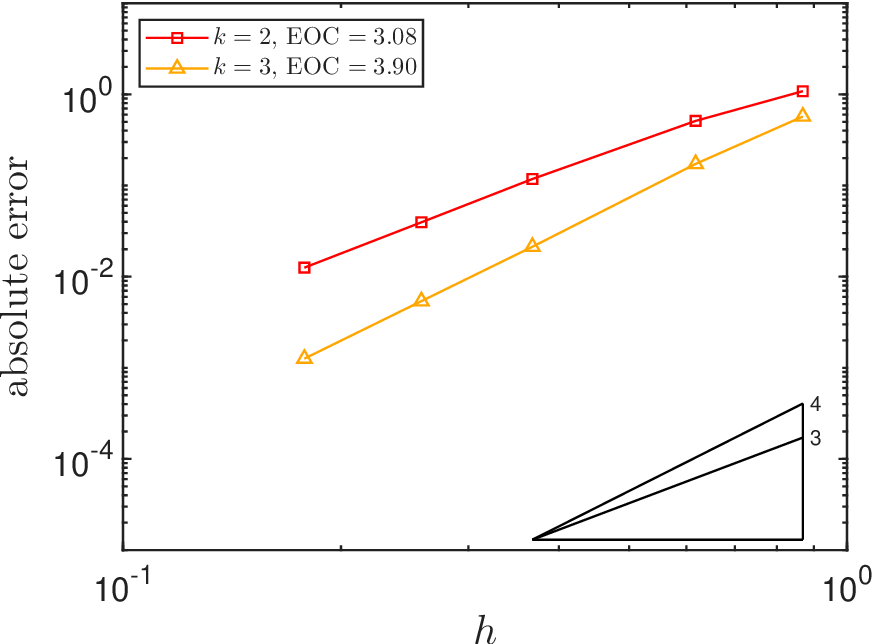}
        \caption{CVT mesh $\mathcal T_{h,\mathrm{3D}}^1$}
        \label{Figure=Numerics=VelocityL2=CVT}
    \end{subfigure}
    \hfill
    \begin{subfigure}[t]{0.49\textwidth}
        \centering
        \includegraphics[width=0.7\linewidth]{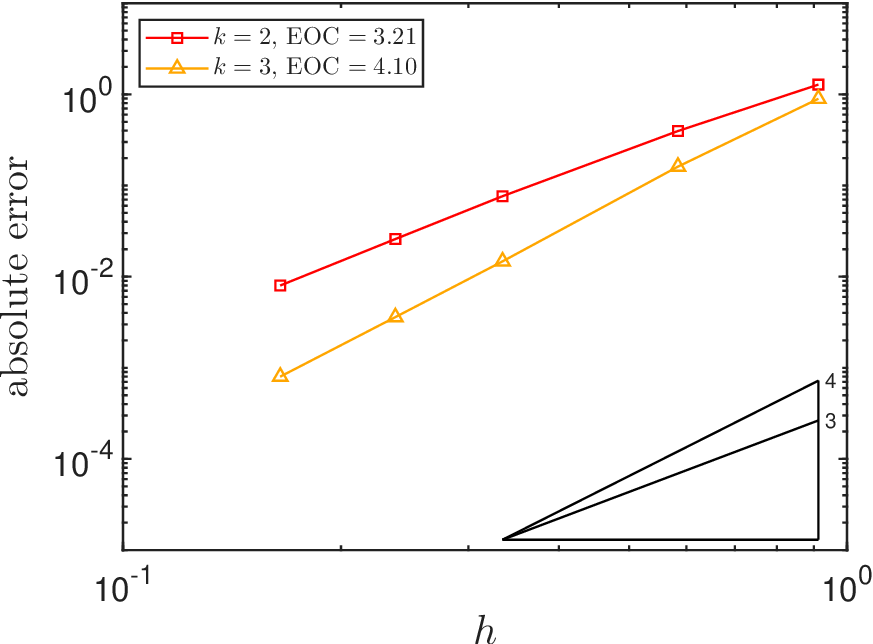}
        \caption{Prism mesh $\mathcal T_{h,\mathrm{3D}}^2$}
        \label{Figure=Numerics=VelocityL2=Prism}
    \end{subfigure}
    \caption{The velocity error $\|\bm u-\Ikh\bm u_h\|_0$ for the conforming SFVEM with $k=2,3$ and $\nu=1$.}
    \label{Figure=Numerics=VelocityL2}
\end{figure}

\begin{figure}[H]
    \centering
    \begin{subfigure}[t]{0.49\textwidth}
        \centering
        \includegraphics[width=0.7\linewidth]{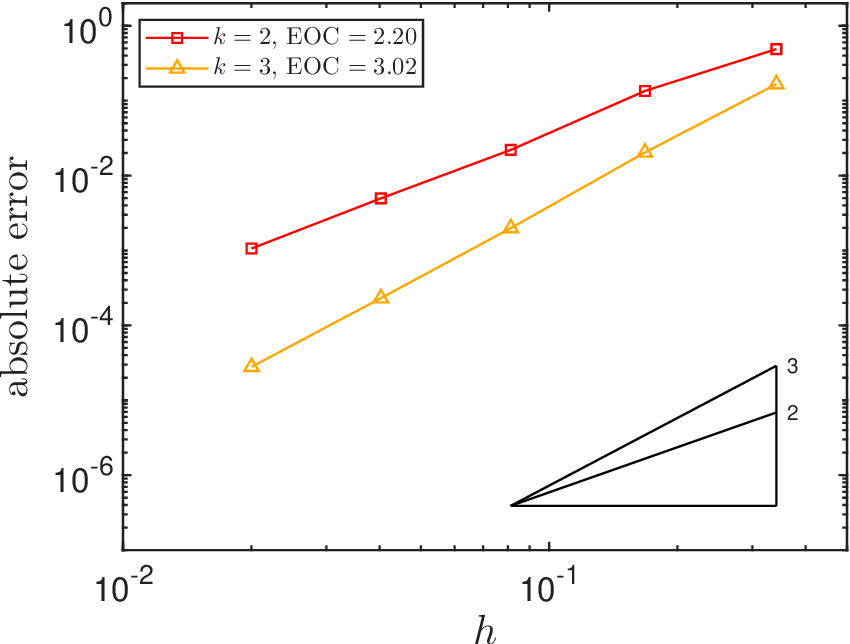}
        \caption{Voronoi mesh $\mathcal T_{h,\mathrm{2D}}^1$}
        \label{Figure=Numerics=PressureL2=Voronoi}
    \end{subfigure}
    \hfill
    \begin{subfigure}[t]{0.49\textwidth}
        \centering
        \includegraphics[width=0.7\linewidth]{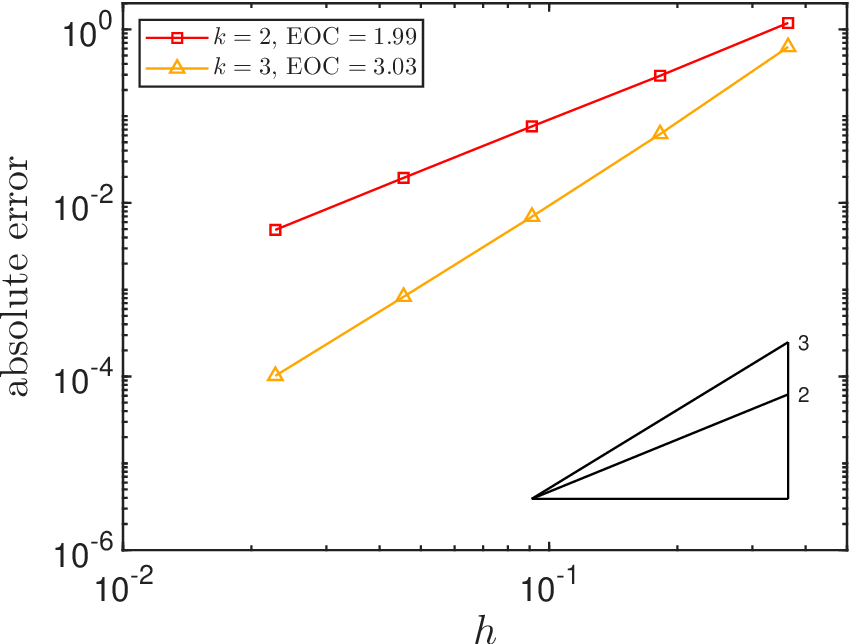}
        \caption{Nonconvex mesh $\mathcal T_{h,\mathrm{2D}}^2$}
        \label{Figure=Numerics=PressureL2=Nonconvex}
    \end{subfigure}

    \begin{subfigure}[t]{0.49\textwidth}
        \centering
        \includegraphics[width=0.7\linewidth]{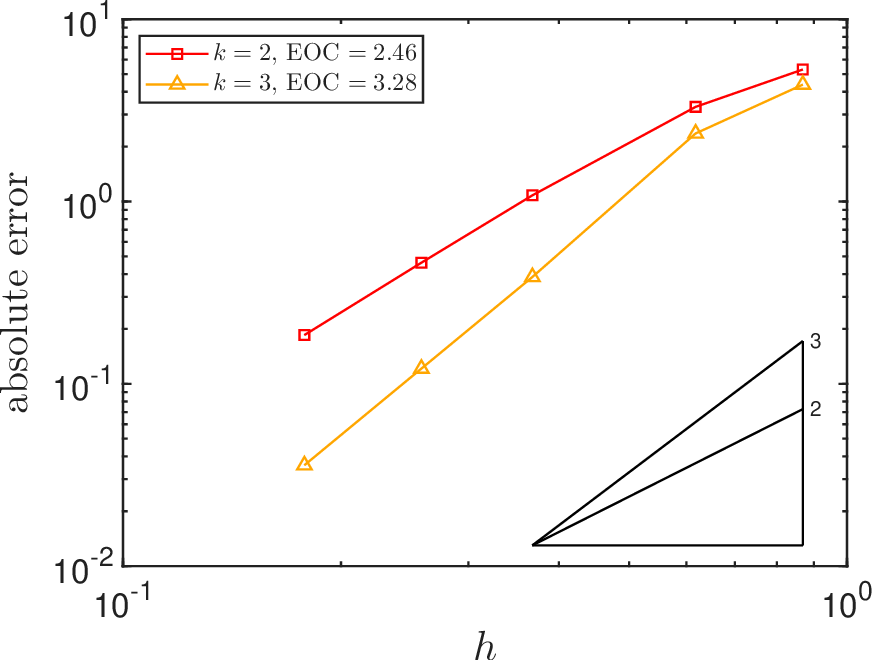}
        \caption{CVT mesh $\mathcal T_{h,\mathrm{3D}}^1$}
        \label{Figure=Numerics=PressureL2=CVT}
    \end{subfigure}
    \hfill
    \begin{subfigure}[t]{0.49\textwidth}
        \centering
        \includegraphics[width=0.7\linewidth]{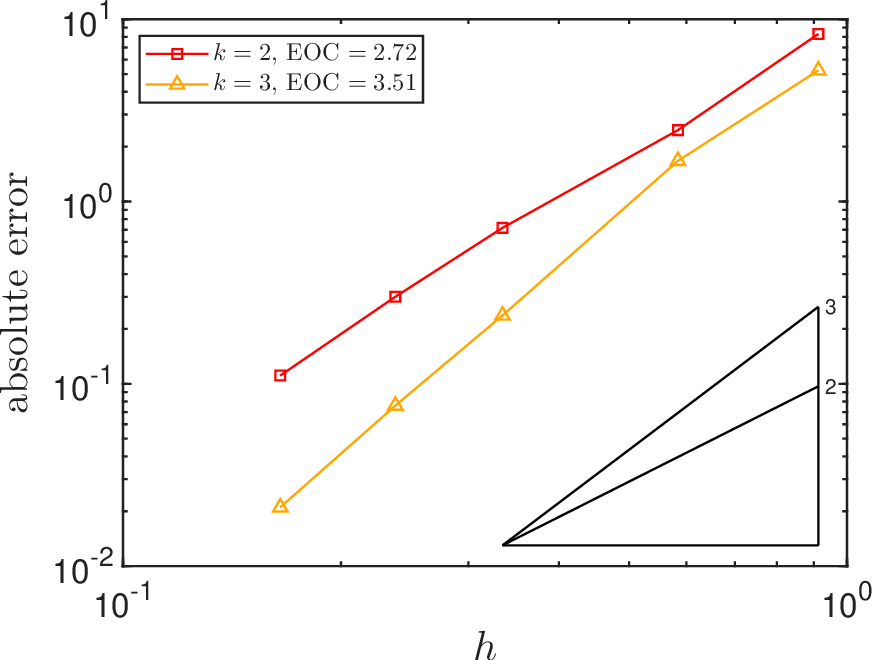}
        \caption{Prism mesh $\mathcal T_{h,\mathrm{3D}}^2$}
        \label{Figure=Numerics=PressureL2=Prism}
    \end{subfigure}
    \caption{The pressure error $\|p-p_h\|_0$ for the conforming SFVEM with $k=2,3$ and $\nu=1$.}
    \label{Figure=Numerics=PressureL2}
\end{figure}

We measure the velocity and pressure errors by
\begin{equation*}
	E_{u,1}=|\bm u-\Ikh\bm u_h|_1,\quad E_{u,0}=\|\bm u-\Ikh\bm u_h\|_0,\quad E_{p,0}=\|p-p_h\|_0.
\end{equation*}
In the figures, EOC denotes the experimental order of convergence, computed as the slope between the two finest mesh levels in the log--log plot of the error against $h$.
For $k=2,3$, the convergence rates of $E_{u,1}$ and $E_{p,0}$ in both two and three dimensions are consistent with the $\mathcal{O}(h^k)$ estimates \eqref{Error=Velocity} and \eqref{Error=Pressure} (Figures~\ref{Figure=Numerics=VelocityH1} and~\ref{Figure=Numerics=PressureL2}). Figure~\ref{Figure=Numerics=VelocityL2} indicates $\mathcal{O}(h^{k+1})$ convergence of the interpolated velocity in the $L^2$-norm.

\subsection{Comparison with the standard conforming VEM} \label{Subsection=VEMComparison}

\begin{figure}[H]
    \centering
    \begin{subfigure}[t]{0.32\textwidth}
        \centering
        \includegraphics[width=0.95\linewidth]{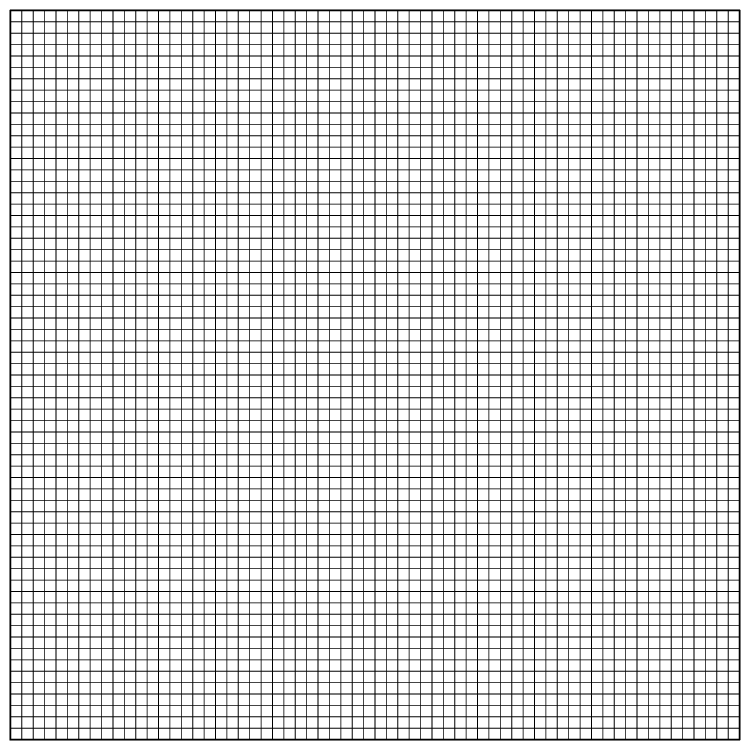}
        \caption{$\epsilon=1$, $\kappa=0$.}
        \label{Figure=Numerics=BoundaryLayerMesh=1}
    \end{subfigure}
    \hfill
    \begin{subfigure}[t]{0.32\textwidth}
        \centering
        \includegraphics[width=0.95\linewidth]{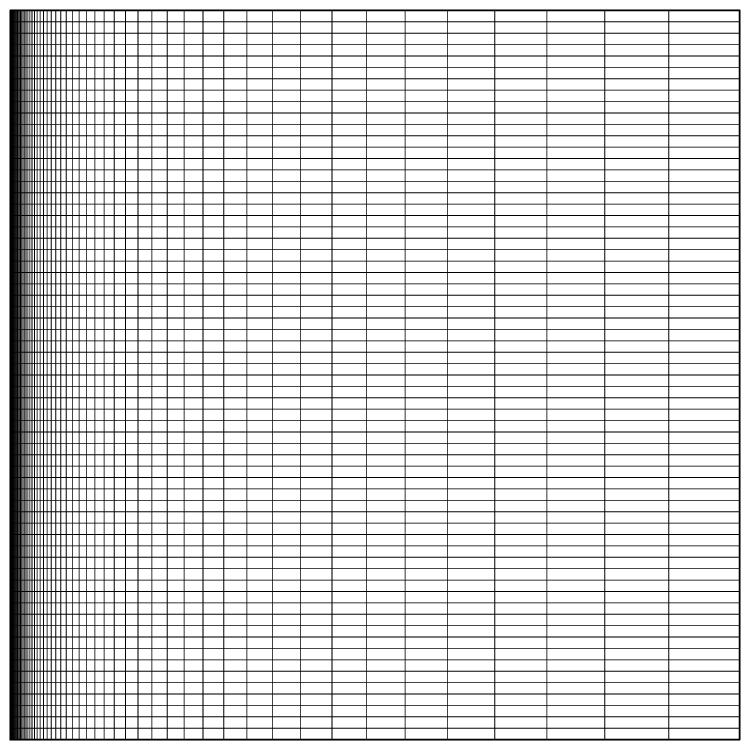}
        \caption{$\epsilon=10^{-2}$, $\kappa\approx6.54$.}
        \label{Figure=Numerics=BoundaryLayerMesh=1e-2}
    \end{subfigure}
    \hfill
    \begin{subfigure}[t]{0.32\textwidth}
        \centering
        \includegraphics[width=0.95\linewidth]{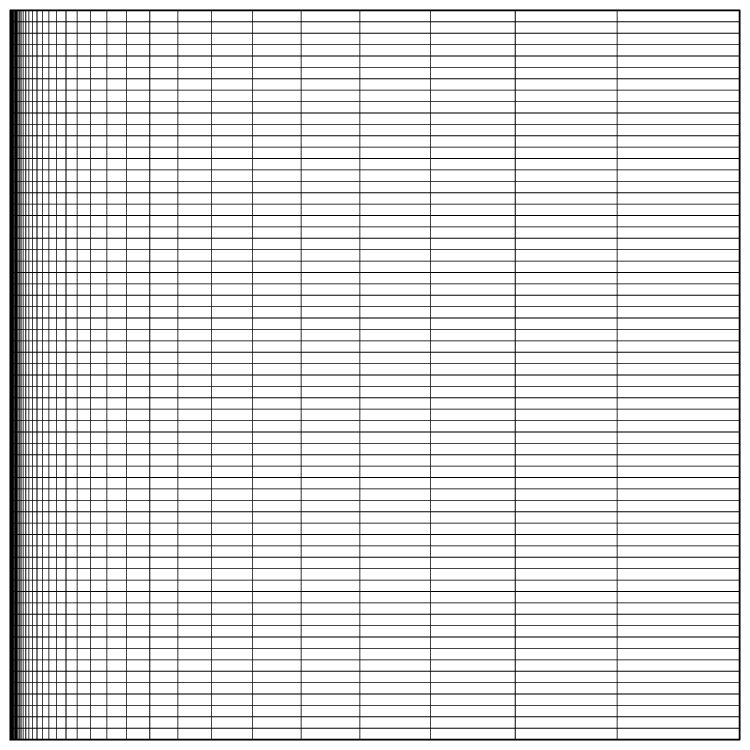}
        \caption{$\epsilon=10^{-4}$, $\kappa\approx11.77$.}
        \label{Figure=Numerics=BoundaryLayerMesh=1e-4}
    \end{subfigure}
    \caption{Boundary-layer-adapted rectangular meshes with $N=64$.}
    \label{Figure=Numerics=BoundaryLayerMeshes}
\end{figure}

For the boundary-layer test on the unit square $\Omega=(0,1)^2$, we set $\nu=1$ and choose the exact velocity and pressure as follows:
\begin{equation*}
	\bm u(x,y)=\begin{pmatrix}F_\epsilon(x)G'(y)\\-F_\epsilon'(x)G(y)\end{pmatrix},\quad p(x,y)=\left(1-e^{-x/\epsilon}\right)\left(y-\frac12\right),
\end{equation*}
where
\begin{equation*}
	F_\epsilon(x)=(1-x)^2\left[x-\epsilon\left(1-e^{-x/\epsilon}\right)\right],\quad G(y)=y^2(1-y)^2.
\end{equation*}
We obtain the body force by substituting $\bm u$ and $p$ into the momentum equation in \eqref{Problem=continuous}. The parameter $\epsilon$ controls the thickness of the layer along $x=0$.
For each $\epsilon\in\{1,10^{-2},10^{-4}\}$, we use an $N\times N$ rectangular mesh with $N=64$ and vertices $(x_i,y_j)$ given by
\begin{equation*}
	x_i=\begin{cases}
		i/N, & \kappa=0,\\
		\displaystyle\frac{e^{\kappa i/N}-1}{e^\kappa-1}, & \kappa>0,
	\end{cases}\quad y_j=j/N,\quad 0\leq i,j\leq N.
\end{equation*}
We choose $\kappa$ so that the elements adjacent to $x=0$ have width $x_1-x_0=\epsilon/N$. Figure~\ref{Figure=Numerics=BoundaryLayerMeshes} shows the resulting meshes.

For $k=2$, the SFVEM scheme \eqref{Problem=Discrete} and the standard conforming VEM of \cite{2018L.VeigaSINUM-VEM4NavierStokes2D} have the same number of global DoFs on each mesh. For the SFVEM, the local load is $(\bm f,\IkK\bm w_h)_K$. The enhanced local velocity space of the standard VEM makes the $L^2$-projection $Q_k^K$ computable, so its local load can be evaluated as $(\bm f,Q_k^K\bm w_h)_K$. The standard VEM also uses $Q_k^K$ together with the $(k-1)$-degree $L^2$-projection of the velocity gradient in the skew-symmetric convective form
\begin{align*}
	c_K^{\mathrm{VEM}}(\bm v_h;\bm u_h,\bm w_h)
	=\frac12\big((Q_{k-1}^K\nabla\bm u_h)Q_k^K\bm v_h,Q_k^K\bm w_h\big)_K
	-\frac12\big((Q_{k-1}^K\nabla\bm w_h)Q_k^K\bm v_h,Q_k^K\bm u_h\big)_K.
\end{align*}
For the viscous term, we use the $H^1$-projection $\Pi_k^K$ and the local DoFs to define
\begin{equation*}
	a_K^{\mathrm{VEM}}(\bm v_h,\bm w_h)=\nu(\nabla\Pi_k^K\bm v_h,\nabla\Pi_k^K\bm w_h)_K+\nu\bm\chi^K(\bm v_h-\Pi_k^K\bm v_h)\cdot\bm\chi^K(\bm w_h-\Pi_k^K\bm w_h),
\end{equation*}
where $\bm\chi^K(\bm v_h)$ is the vector of boundary point values and normalized element moments of $\bm v_h$. Both methods use the same divergence form $b$ for the velocity--pressure coupling.

For the SFVEM, we compute the velocity errors from the interpolated velocity as in the convergence tests:
\begin{equation*}
	E_{u,1}^{\mathrm{SFVEM}}=|\bm u-\Ikh\bm u_h^{\mathrm{SFVEM}}|_1,\quad E_{u,0}^{\mathrm{SFVEM}}=\|\bm u-\Ikh\bm u_h^{\mathrm{SFVEM}}\|_0.
\end{equation*}
For the standard VEM, the corresponding velocity errors are
\begin{equation*}
	E_{u,1}^{\mathrm{VEM}}=|\bm u-\Pi_k^h\bm u_h^{\mathrm{VEM}}|_{1,h},\quad E_{u,0}^{\mathrm{VEM}}=\|\bm u-Q_k^h\bm u_h^{\mathrm{VEM}}\|_0.
\end{equation*}
For both methods, the pressure error is $E_{p,0}=\|p-p_h\|_0$.

For each method, we start the Picard iteration from the discrete Stokes solution and stop when both the normalized nonlinear residual and the velocity increment in the discrete energy norm are at most $10^{-8}$. The reported assembly time $T_{\mathrm{asm}}$ covers the initial assembly of the fixed matrices and load (including the local projections or interpolation and the setup for convection) and all subsequent convection matrix updates through the final residual evaluation. Table~\ref{Table=Numerics=VEMComparison} reports the ratios
\begin{equation*}
	R_{u,1}=\frac{E_{u,1}^{\mathrm{VEM}}}{E_{u,1}^{\mathrm{SFVEM}}},\quad R_{u,0}=\frac{E_{u,0}^{\mathrm{VEM}}}{E_{u,0}^{\mathrm{SFVEM}}},\quad R_p=\frac{E_{p,0}^{\mathrm{VEM}}}{E_{p,0}^{\mathrm{SFVEM}}},\quad R_{\mathrm{asm}}=\frac{T_{\mathrm{asm}}^{\mathrm{VEM}}}{T_{\mathrm{asm}}^{\mathrm{SFVEM}}}.
\end{equation*}

\begin{table}[H]
\centering
\caption{Errors and assembly times (s) for the boundary-layer test with $k=2$ and $\nu=1$.}
\label{Table=Numerics=VEMComparison}
\setlength{\tabcolsep}{3pt}
\resizebox{\textwidth}{!}{%
\begin{tabular}{c|ccc|ccc|ccc|ccc}
\hline
$\epsilon$ & $E_{u,1}^{\mathrm{VEM}}$ & $E_{u,1}^{\mathrm{SFVEM}}$ & $R_{u,1}$
& $E_{u,0}^{\mathrm{VEM}}$ & $E_{u,0}^{\mathrm{SFVEM}}$ & $R_{u,0}$
& $E_{p,0}^{\mathrm{VEM}}$ & $E_{p,0}^{\mathrm{SFVEM}}$ & $R_p$
& $T_{\mathrm{asm}}^{\mathrm{VEM}}$ & $T_{\mathrm{asm}}^{\mathrm{SFVEM}}$ & $R_{\mathrm{asm}}$ \\
\hline
$1$ & $1.852\mathrm{e}{-5}$ & $1.994\mathrm{e}{-5}$ & $0.93$ & $3.547\mathrm{e}{-8}$ & $2.829\mathrm{e}{-8}$ & $1.25$ & $1.374\mathrm{e}{-5}$ & $1.375\mathrm{e}{-5}$ & $1.00$ & $1.31$ & $0.32$ & $4.03$ \\
$10^{-2}$ & $4.103\mathrm{e}{-4}$ & $6.058\mathrm{e}{-4}$ & $0.68$ & $1.919\mathrm{e}{-6}$ & $2.332\mathrm{e}{-6}$ & $0.82$ & $1.122\mathrm{e}{-4}$ & $1.092\mathrm{e}{-4}$ & $1.03$ & $1.36$ & $0.37$ & $3.70$ \\
$10^{-4}$ & $1.814\mathrm{e}{+0}$ & $5.117\mathrm{e}{-3}$ & $3.55\mathrm{e}{+2}$ & $5.022\mathrm{e}{-2}$ & $1.454\mathrm{e}{-5}$ & $3.45\mathrm{e}{+3}$ & $1.093\mathrm{e}{+1}$ & $3.572\mathrm{e}{-2}$ & $3.06\mathrm{e}{+2}$ & $1.41$ & $0.35$ & $4.03$ \\
\hline
\end{tabular}}
\end{table}
Table~\ref{Table=Numerics=VEMComparison} shows that the two methods give comparable errors for $\epsilon=1$. At $\epsilon=10^{-2}$, the two methods still give errors of the same order of magnitude in each norm, with smaller velocity errors for the standard VEM. On the most anisotropic mesh ($\epsilon=10^{-4}$), the SFVEM reduces the velocity $H^1$ and pressure $L^2$ errors by more than two orders of magnitude relative to the standard VEM. The reduction in the velocity $L^2$ error exceeds three orders of magnitude. On all three meshes, assembly for the SFVEM takes about one quarter of the time required for the standard VEM.

\subsection{Comparison at low viscosities}\label{Subsection=LowViscosityComparison}

To examine the behavior of the two methods as the viscosity decreases, we take $\nu\in\{1,10^{-1},10^{-2},10^{-3},10^{-4}\}$. For all these values, we use the following exact velocity and pressure on $\Omega=(0,1)^2$:
\begin{equation*}
    \psi=\sin^2(\pi x)\sin^2(\pi y),\quad \bm u=\begin{pmatrix}1+a\psi_y\\-a\psi_x\end{pmatrix},\quad p=a\sin(2\pi x)\cos(2\pi y).
\end{equation*}
Here $a=10^{-4}$ is chosen to keep the body force small over the tested viscosity range. The velocity is divergence-free and satisfies $\bm u=(1,0)^{\top}$ on $\partial\Omega$, while the pressure has zero mean. For each $\nu$, the body force is determined from the momentum equation.

We compare the two methods with $k=2$ on Voronoi meshes with $h=4.028\times10^{-2}$ and $h=2.003\times10^{-2}$, both from the family $\mathcal T_{h,\mathrm{2D}}^1$ shown in Figure~\ref{Figure=Numerics=Mesh=Voronoi}. The Picard iterations start from the respective discrete Stokes solutions, with a maximum of 1000 iterations and a tolerance of $10^{-10}$ for both the normalized nonlinear residual and velocity increment.
The results are reported in Tables~\ref{Table=Numerics=LowViscosityComparisonCoarse} and~\ref{Table=Numerics=LowViscosityComparisonFine}, using the error measures, assembly times, and ratios defined in Subsection~\ref{Subsection=VEMComparison}. A dagger indicates that the iteration stopped before convergence because the stagnation criterion was met.

\begin{table}[H]
\centering
\caption{Comparison of VEM and SFVEM at low viscosities for $h=4.028\times10^{-2}$.}
\label{Table=Numerics=LowViscosityComparisonCoarse}
\setlength{\tabcolsep}{3pt}
\resizebox{\textwidth}{!}{%
\begin{tabular}{c|ccc|ccc|ccc|ccc}
\hline
$\nu$ & $E_{u,1}^{\mathrm{VEM}}$ & $E_{u,1}^{\mathrm{SFVEM}}$ & $R_{u,1}$
& $E_{u,0}^{\mathrm{VEM}}$ & $E_{u,0}^{\mathrm{SFVEM}}$ & $R_{u,0}$
& $E_{p,0}^{\mathrm{VEM}}$ & $E_{p,0}^{\mathrm{SFVEM}}$ & $R_p$
& $T_{\mathrm{asm}}^{\mathrm{VEM}}$ & $T_{\mathrm{asm}}^{\mathrm{SFVEM}}$ & $R_{\mathrm{asm}}$ \\
\hline
$1$ & $3.594\mathrm{e}{-6}$ & $3.659\mathrm{e}{-6}$ & $0.98$ & $1.485\mathrm{e}{-8}$ & $1.432\mathrm{e}{-8}$ & $1.04$ & $3.114\mathrm{e}{-7}$ & $4.967\mathrm{e}{-7}$ & $0.63$ & $0.94$ & $0.25$ & $3.72$ \\
$10^{-1}$ & $3.615\mathrm{e}{-6}$ & $3.716\mathrm{e}{-6}$ & $0.97$ & $1.602\mathrm{e}{-8}$ & $1.442\mathrm{e}{-8}$ & $1.11$ & $1.684\mathrm{e}{-7}$ & $1.694\mathrm{e}{-7}$ & $0.99$ & $1.04$ & $0.28$ & $3.71$ \\
$10^{-2}$ & $5.676\mathrm{e}{-6}$ & $7.475\mathrm{e}{-6}$ & $0.76$ & $6.567\mathrm{e}{-8}$ & $2.473\mathrm{e}{-8}$ & $2.66$ & $1.673\mathrm{e}{-7}$ & $1.631\mathrm{e}{-7}$ & $1.03$ & $1.04$ & $0.31$ & $3.37$ \\
$10^{-3}$ & $7.026\mathrm{e}{-5}$ & $5.036\mathrm{e}{-5}$ & $1.40$ & $4.293\mathrm{e}{-7}$ & $3.117\mathrm{e}{-7}$ & $1.38$ & $2.039\mathrm{e}{-7}$ & $2.130\mathrm{e}{-7}$ & $0.96$ & $1.68$ & $0.58$ & $2.89$ \\
$10^{-4}$ & $5.553\mathrm{e}{+1}^{\dagger}$ & $9.545\mathrm{e}{+1}^{\dagger}$ & $0.58$ & $4.250\mathrm{e}{-1}^{\dagger}$ & $2.900\mathrm{e}{-1}^{\dagger}$ & $1.47$ & $1.673\mathrm{e}{-1}^{\dagger}$ & $2.504\mathrm{e}{-1}^{\dagger}$ & $0.67$ & $3.40^{\dagger}$ & $2.71^{\dagger}$ & $1.26$ \\
\hline
\end{tabular}}
\end{table}

\begin{table}[H]
\centering
\caption{Comparison of VEM and SFVEM at low viscosities for $h=2.003\times10^{-2}$.}
\label{Table=Numerics=LowViscosityComparisonFine}
\setlength{\tabcolsep}{3pt}
\resizebox{\textwidth}{!}{%
\begin{tabular}{c|ccc|ccc|ccc|ccc}
\hline
$\nu$ & $E_{u,1}^{\mathrm{VEM}}$ & $E_{u,1}^{\mathrm{SFVEM}}$ & $R_{u,1}$
& $E_{u,0}^{\mathrm{VEM}}$ & $E_{u,0}^{\mathrm{SFVEM}}$ & $R_{u,0}$
& $E_{p,0}^{\mathrm{VEM}}$ & $E_{p,0}^{\mathrm{SFVEM}}$ & $R_p$
& $T_{\mathrm{asm}}^{\mathrm{VEM}}$ & $T_{\mathrm{asm}}^{\mathrm{SFVEM}}$ & $R_{\mathrm{asm}}$ \\
\hline
$1$ & $8.952\mathrm{e}{-7}$ & $9.091\mathrm{e}{-7}$ & $0.98$ & $1.848\mathrm{e}{-9}$ & $1.785\mathrm{e}{-9}$ & $1.04$ & $6.472\mathrm{e}{-8}$ & $1.066\mathrm{e}{-7}$ & $0.61$ & $4.08$ & $0.95$ & $4.31$ \\
$10^{-1}$ & $9.007\mathrm{e}{-7}$ & $9.238\mathrm{e}{-7}$ & $0.98$ & $2.024\mathrm{e}{-9}$ & $1.797\mathrm{e}{-9}$ & $1.13$ & $4.154\mathrm{e}{-8}$ & $4.164\mathrm{e}{-8}$ & $1.00$ & $3.97$ & $0.94$ & $4.23$ \\
$10^{-2}$ & $1.357\mathrm{e}{-6}$ & $1.880\mathrm{e}{-6}$ & $0.72$ & $8.507\mathrm{e}{-9}$ & $2.898\mathrm{e}{-9}$ & $2.94$ & $4.131\mathrm{e}{-8}$ & $4.047\mathrm{e}{-8}$ & $1.02$ & $4.37$ & $1.10$ & $3.96$ \\
$10^{-3}$ & $1.780\mathrm{e}{-5}$ & $1.454\mathrm{e}{-5}$ & $1.22$ & $7.287\mathrm{e}{-8}$ & $3.248\mathrm{e}{-8}$ & $2.24$ & $4.555\mathrm{e}{-8}$ & $4.257\mathrm{e}{-8}$ & $1.07$ & $4.94$ & $1.71$ & $2.90$ \\
$10^{-4}$ & $3.872\mathrm{e}{-2}^{\dagger}$ & $5.818\mathrm{e}{-5}$ & $6.65\mathrm{e}{+2}$ & $1.494\mathrm{e}{-4}^{\dagger}$ & $1.983\mathrm{e}{-7}$ & $7.53\mathrm{e}{+2}$ & $2.320\mathrm{e}{-5}^{\dagger}$ & $9.657\mathrm{e}{-8}$ & $2.40\mathrm{e}{+2}$ & $2.78^{\dagger}$ & $9.09$ & $0.31$ \\
\hline
\end{tabular}}
\end{table}

The two methods provide comparable accuracy over most of the tested viscosity range, with lower assembly costs for the SFVEM. The advantage of the SFVEM becomes clearer at the smallest viscosity on the finer mesh, where it converges and gives substantially smaller errors, while the VEM stops before convergence.
The additional Picard iterations increase the cumulative assembly cost of the SFVEM in this case. On the coarser mesh, neither method converges at the smallest viscosity, indicating that mesh resolution remains important.

\section{Conclusion}\label{Section=Conclusion}
For the steady incompressible Navier--Stokes equations in two and three dimensions, we use a single conforming interpolant of the virtual velocity to assemble both the viscous and the skew-symmetric convective terms. The modified polynomial projection combines the $H^1$-projection with the available moments through degree $k-2$, so the interpolation requires only partial face enhancement in three dimensions and no enhancement in two dimensions. The $H^1$-seminorm equivalence gives coercivity of the discrete viscous form, while the conformity of the interpolant allows us to compare the convective terms directly in the continuous and discrete momentum equations.

Under the small-data condition, the Picard iteration converges to the unique discrete solution. For sufficiently regular exact solutions, we obtain $\mathcal{O}(h^k)$ error estimates for both the virtual and interpolated velocities in the $H^1$-seminorm and for the pressure in the $L^2$-norm. The tests with $k=2,3$ support the predicted convergence rates for the interpolated velocity and the pressure and indicate $\mathcal{O}(h^{k+1})$ convergence of the interpolated velocity in the $L^2$-norm. In the boundary-layer test, the SFVEM required about one quarter of the assembly time of the standard conforming VEM on all three meshes and reduced the velocity and pressure errors by more than two orders of magnitude on the most anisotropic mesh.
In the low-viscosity test at $\nu=10^{-4}$, the Picard iteration on the finer mesh reached the prescribed tolerance for the SFVEM, while the iteration for the standard VEM stopped before reaching it.

\section*{Acknowledgments}
The work was supported by National Natural Science Foundation of China (No. 12371411). The author Jikun Zhao was funded by Training Program for Young Backbone Teachers in Higher Education Institutions of Henan Province (No. 2025GGJS005). The author Bei Zhang was funded by Cultivation Program for Young Backbone Teachers in Henan University of Technology.

\bibliography{../ReferencesForPaper}

\begin{thebibliography}{10}

\bibitem{2024D.Adak-MoleyVEMforNavierStokesStream}
D.~Adak, D.~Mora, and A.~Silgado.
\newblock The {M}orley-type virtual element method for the {N}avier-{S}tokes
  equations in stream-function form.
\newblock {\em Comput. Methods Appl. Mech. Engrg.}, 419:116573, 2024.

\bibitem{2013B.Ahmad-EnhanceVEM}
B.~Ahmad, A.~Alsaedi, F.~Brezzi, L.~D. Marini, and A.~Russo.
\newblock Equivalent projectors for virtual element methods.
\newblock {\em Comput. Math. Appl.}, 66(3):376--391, 2013.

\bibitem{2021S.AlvarezCMAME-2DMHDandVEM}
S.~N. Alvarez, V.~Bokil, V.~Gyrya, and G.~Manzini.
\newblock The virtual element method for resistive magnetohydrodynamics.
\newblock {\em Comput. Methods Appl. Mech. Engrg.}, 381:113815, 2021.

\bibitem{2014L.Beirao-SINUMStreamVEFormulationforStokes}
P.~F. Antonietti, L.~Beir\~ao~da Veiga, D.~Mora, and M.~Verani.
\newblock A stream virtual element formulation of the {S}tokes problem on
  polygonal meshes.
\newblock {\em SIAM J. Numer. Anal.}, 52(1):386--404, 2014.

\bibitem{2013L.Beirao-BasicPrincipleVEM}
L.~Beir\~{a}o~da Veiga, F.~Brezzi, A.~Cangiani, G.~Manzini, L.~D. Marini, and
  A.~Russo.
\newblock Basic principles of virtual element methods.
\newblock {\em Math. Models Methods Appl. Sci.}, 23(1):199--214, 2013.

\bibitem{2014L.Beirao-CodeVEM}
L.~Beir\~ao~da Veiga, F.~Brezzi, L.~D. Marini, and A.~Russo.
\newblock The hitchhiker's guide to the virtual element method.
\newblock {\em Math. Models Methods Appl. Sci.}, 24(8):1541--1573, 2014.

\bibitem{2022L.Veiga-CMAMEPRobustCurlVEMforStokes}
L.~Beir\~{a}o~da Veiga, F.~Dassi, D.~Di~Pietro, and J.~Droniou.
\newblock Arbitrary-order pressure-robust {DDR} and {VEM} methods for the
  {S}tokes problem on polyhedral meshes.
\newblock {\em Comput. Methods Appl. Mech. Engrg.}, 397:115061, 2022.

\bibitem{2023L.Veiga-VEM3DMHDModel}
L.~Beir\~ao~da Veiga, F.~Dassi, G.~Manzini, and L.~Mascotto.
\newblock The virtual element method for the 3{D} resistive magnetohydrodynamic
  model.
\newblock {\em Math. Models Methods Appl. Sci.}, 33(3):643--686, 2023.

\bibitem{2020L.Veiga-3DStokesVEAndComplex}
L.~Beir\~ao~da Veiga, F.~Dassi, and G.~Vacca.
\newblock The {S}tokes complex for virtual elements in three dimensions.
\newblock {\em Math. Models Methods Appl. Sci.}, 30(3):477--512, 2020.

\bibitem{2017L.Beirao-divergencefreeVEStokes}
L.~Beir\~ao~da Veiga, C.~Lovadina, and G.~Vacca.
\newblock Divergence free virtual elements for the {S}tokes problem on
  polygonal meshes.
\newblock {\em ESAIM Math. Model. Numer. Anal.}, 51(2):509--535, 2017.

\bibitem{2018L.VeigaSINUM-VEM4NavierStokes2D}
L.~Beir\~ao~da Veiga, C.~Lovadina, and G.~Vacca.
\newblock Virtual elements for the {N}avier-{S}tokes problem on polygonal
  meshes.
\newblock {\em SIAM J. Numer. Anal.}, 56(3):1210--1242, 2018.

\bibitem{2019L.Veiga-StokesComplexVEStream2DandNavierStokes}
L.~Beir\~ao~da Veiga, D.~Mora, and G.~Vacca.
\newblock The {S}tokes complex for virtual elements with application to
  {N}avier-{S}tokes flows.
\newblock {\em J. Sci. Comput.}, 81(2):990--1018, 2019.

\bibitem{2017S.Brenner-SomeEstimatesForVEM}
S.~C. Brenner, Q.~Guan, and L.-Y. Sung.
\newblock Some estimates for virtual element methods.
\newblock {\em Comput. Methods Appl. Math.}, 17(4):553--574, 2017.

\bibitem{2016A.Cangiani-NCVEMStokes}
A.~Cangiani, V.~Gyrya, and G.~Manzini.
\newblock The nonconforming virtual element method for the {S}tokes equations.
\newblock {\em SIAM J. Numer. Anal.}, 54(6):3411--3435, 2016.

\bibitem{2024ChenChunyu-SINUMVEMNoStabilization}
C.~Chen, X.~Huang, and H.~Wei.
\newblock Virtual element methods without extrinsic stabilization.
\newblock {\em SIAM J. Numer. Anal.}, 62(1):567--591, 2024.

\bibitem{2018ChenLong-ErrorAnalysisVEM}
L.~Chen and J.~Huang.
\newblock Some error analysis on virtual element methods.
\newblock {\em Calcolo}, 55(1):5, 2018.

\bibitem{2019F.Dassi-BricksVEM2D}
F.~Dassi and G.~Vacca.
\newblock Bricks for the mixed high-order virtual element method: Projectors
  and differential operators.
\newblock {\em Appl. Numer. Math.}, 155:140--159, 2020.

\bibitem{2022D.Frerichs-VEMPRobustForStokes-IMA}
D.~Frerichs and C.~Merdon.
\newblock Divergence-preserving reconstructions on polygons and a really
  pressure-robust virtual element method for the {S}tokes problem.
\newblock {\em IMA J. Numer. Anal.}, 42(1):597--619, 2022.

\bibitem{1986V.Girault-FEMforNavierStokesEquations}
V.~Girault and P.-A. Raviart.
\newblock {\em Finite element methods for {N}avier-{S}tokes equations: Theory
  and algorithms}, volume~5 of {\em Springer Series in Computational
  Mathematics}.
\newblock Springer-Verlag, Berlin, 1986.

\bibitem{2026HuangJianguo-DivergenceVEMforNavierStokesBoundaryDoF}
J.~Huang and W.~Wang.
\newblock A new divergence-free virtual element method for 3{D}
  {N}avier-{S}tokes problems.
\newblock {\em Comput. Methods Appl. Mech. Engrg.}, 461:119134, 2026.

\bibitem{2019D.Irisarri-VEMforUnsteadtNavierStokes}
D.~Irisarri and G.~Hauke.
\newblock Stabilized virtual element method for the incompressible
  {N}avier-{S}tokes equations.
\newblock In {\em Fifteenth {I}nternational {C}onference {Z}aragoza-{P}au on
  {M}athematics and its {A}pplications}, volume~42 of {\em Monogr. Mat.
  Garc\'ia Galdeano}, pages 143--152. Prensas Univ. Zaragoza, Zaragoza, 2019.

\bibitem{2026LiuXin-LowestVEMforNavierStokesSmallViscosity}
X.~Liu, Q.~Song, R.~Zhang, and Z.~Chen.
\newblock The lowest-order stabilized virtual element method for the
  evolutionary {N}avier-{S}tokes equations with small viscosity.
\newblock {\em J. Sci. Comput.}, 106(2):52, 2026.

\bibitem{2023MengJian-StokesLikeVEProperty}
J.~Meng, L.~Beir\~ao~da Veiga, and L.~Mascotto.
\newblock Stability and interpolation properties for {S}tokes-like virtual
  element spaces.
\newblock {\em J. Sci. Comput.}, 94(3):56, 2023.

\bibitem{2023L.Veiga-2DMHDandVEM}
S.~Naranjo-Alvarez, L.~Beir\~ao~da Veiga, V.~A. Bokil, F.~Dassi, V.~Gyrya, and
  G.~Manzini.
\newblock The virtual element method for a 2{D} incompressible {MHD} system.
\newblock {\em Math. Comput. Simulation}, 211:301--328, 2023.

\bibitem{2018G.Vacca-H1ConformingVEForDarcyStokes}
G.~Vacca.
\newblock An {$H^1$}-conforming virtual element for {D}arcy and {B}rinkman
  equations.
\newblock {\em Math. Models Methods Appl. Sci.}, 28(1):159--194, 2018.

\bibitem{2021WeiHuayi-SINUMNCVEMforStokesInAnyDimensions}
H.~Wei, X.~Huang, and A.~Li.
\newblock Piecewise divergence-free nonconforming virtual elements for {S}tokes
  problem in any dimensions.
\newblock {\em SIAM J. Numer. Anal.}, 59(3):1835--1856, 2021.

\bibitem{2023ZhangBei-NCVEMforNavierStokes}
B.~Zhang, J.~Zhao, and M.~Li.
\newblock The divergence-free nonconforming virtual element method for the
  {N}avier-{S}tokes problem.
\newblock {\em Numer. Methods Partial Differential Equations},
  39(3):1977--1995, 2023.

\bibitem{2019ZhaoJikun-SINUMDivFreeNCVEMforStokes}
J.~Zhao, B.~Zhang, S.~Mao, and S.~Chen.
\newblock The divergence-free nonconforming virtual element for the {S}tokes
  problem.
\newblock {\em SIAM J. Numer. Anal.}, 57(6):2730--2759, 2019.

\bibitem{2026ZhaoJikun-SFVEMPoisson}
J.~Zhao, W.~Zhu, B.~Zhang, and S.~Mao.
\newblock Stabilization-free virtual element methods based on finite element
  interpolation.
\newblock {\em Math. Comp.}, 2026.
\newblock \url{https://doi.org/10.1090/mcom/4292}.

\bibitem{SFVEMStokes}
W.~Zhu, J.~Zhao, and B.~Zhang.
\newblock Stabilization-free virtual element methods for the {Stokes}
  equations.
\newblock {\em ESAIM Math. Model. Numer. Anal.}, 2026.
\newblock In Revision.

\end{thebibliography}
\end{document}